\documentclass{amsart}
\usepackage{amsfonts}
\usepackage[T1]{fontenc}
\usepackage{hyperref}
\hypersetup{
	pdftitle={Cut-and-join equations for G(m,p,n)},
	pdfsubject={},
	pdfauthor={},
	pdfkeywords={}
}

\usepackage{amsmath,amssymb}
\usepackage{xcolor}
\usepackage{amsthm}
\usepackage{pdflscape}
\usepackage{float}
\usepackage{graphicx}
\usepackage{mathtools}
\usepackage[all]{xy}
\usepackage{todonotes}
\usepackage{autonum}
\usepackage{tikz-cd}

\newcommand\bydef{\stackrel{\mathclap{\normalfont\mbox{\tiny def}}}{=}}
 
\newcommand{\Complex}{\mathbb{C}}
\newcommand{\Integer}{\mathbb{Z}} 

\newcommand{\pder}[2]{\frac{\partial #1}{\partial #2}}
\newcommand{\pdertwo}[3]{\frac{\partial^2 #1}{\partial #2 \partial #3}}

\newtheorem{theorem}{Theorem}[section]
\newtheorem{corollary}[theorem]{Corollary}
\newtheorem{proposition}[theorem]{Proposition}
\newtheorem{lemma}[theorem]{Lemma}

\newtheorem{introthm}{Theorem}

\theoremstyle{definition}
\newtheorem{definition}[theorem]{Definition}

\newtheorem{example}[theorem]{Example}

\theoremstyle{remark}
\newtheorem{remark}[theorem]{Remark}

\title{Cut-and-join equations for $G(m,p,n)$}

\author[R.~Fesler]{Raphaël Fesler}
\address{R.~Fesler: Guangdong Technion-Israel Institute of Technology, Daxue lu 241, 515063, Shantou, Guangdong,
P.R. of China}
\email{raphael.fesler@gtiit.edu.cn}
\author[D.~Gorodkov]{Denis Gorodkov}
\address{D.~Gorodkov: The Fields Institute for Research in Mathematical Sciences,
222 College Street, Toronto, Ontario M5T 3J1, Canada}
\email{denis.gorod@gmail.com}
\thanks{The work of the first author is supported by the Russian Science Foundation  (project 25-11-00058)}
\begin{document}
	
	\begin{abstract}
		We study Hurwitz numbers of the complex reflection groups $G(m,p,n)$, which count
		factorizations into reflections of prescribed types. Unlike for the wreath products
		$G(m,1,n)$, conjugacy classes split in $G(m,p,n)$. We decompose the centre of the
		group algebra of $G(m,p,n)$ into eigenspaces of the cyclic symmetry permuting split
		classes, and identify each eigenspace with part of the centre of a smaller wreath
		product, on which multiplication by reflections acts by rescaled cut-and-join
		operators. We deduce cut-and-join equations for the generating function of the Hurwitz
		numbers. For $G(m,m,n)$ we also give a model in terms of ribbon decompositions.
	\end{abstract}
	
	\maketitle
	\tableofcontents
	
	\section{Introduction}\label{Sec:Intro}

\subsection{Hurwitz numbers and the cut-and-join equation}

Hurwitz numbers count branched coverings of the Riemann sphere with prescribed
ramification. Through the monodromy representation, a covering of degree $n$ with $M$
simple branch points and one further branch point of ramification type $\lambda$
corresponds to a sequence of $M$ transpositions of $S_n$ whose product has cycle type
$\lambda$. This translation goes back to Hurwitz~\cite{Hur91}, who also found a product
formula for the number of minimal transitive factorizations. A century later, Goulden
and Jackson~\cite{GJ97} introduced the \emph{cut-and-join equation}. In its linear form,
it states that a suitably normalized generating function $\mathcal H(\beta,\mathbf q)$ of
Hurwitz numbers satisfies
\[
    \pder{\mathcal H}{\beta}=\mathcal{CJ}\,(\mathcal H),\qquad
    \mathcal{CJ}=\frac12\sum_{i,j\ge1}\Bigl((i+j)\,q_iq_j\pder{}{q_{i+j}}
    +ij\,q_{i+j}\pdertwo{}{q_i}{q_j}\Bigr),
\]
which expresses the fact that multiplying a permutation by a transposition either cuts
one of its cycles into two or joins two of its cycles into one.

The cut-and-join equation links Hurwitz numbers to integrable hierarchies, of which their
generating functions are $\tau$-functions~\cite{DJM00,Oko00}, and, through the ELSV
formula~\cite{ELSV01}, to the intersection theory of moduli spaces of curves. The
interplay between these two sides has been very fruitful; see for
instance~\cite{LZ07,Kaz09,Kra21}.

\subsection{Factorizations in reflection groups}

A second line of development replaces the symmetric group by a reflection group, and
transpositions by reflections. The symmetric group $S_n$ is the first member of the
infinite family of complex reflection groups $G(m,p,n)$ of the Shephard--Todd
classification~\cite{ST54}, see also~\cite{LT09}. For positive integers $m,p,n$ with
$p\mid m$, the group $G(m,p,n)$ consists of the $n\times n$ monomial matrices whose
non-zero entries are $m$-th roots of unity and whose product of non-zero entries is an
$(m/p)$-th root of unity. Besides $S_n=G(1,1,n)$, the family includes the Weyl groups
$B_n=G(2,1,n)$ and $D_n=G(2,2,n)$ and the dihedral groups $G(m,m,2)$.

Factorizations into reflections in these groups have been studied from several points of
view. Chapuy and Stump~\cite{CS14} counted factorizations of Coxeter elements into
reflections in well-generated complex reflection groups, and Chapuy and
Douvropoulos~\cite{CD20} studied Coxeter factorizations with generalized
Jucys--Murphy weights. Bini, Goulden and Jackson~\cite{BGJ08} studied transitive
factorizations in the hyperoctahedral group $G(2,1,n)$ for two natural notions of
transitivity; Lewis and Morales~\cite{LM20} enumerated factorizations of Coxeter elements
of $G(m,1,n)$ and $G(m,m,n)$ into arbitrary factors; and Polak and Ross~\cite{PR20}
established an analogue of the polynomiality of Hurwitz numbers for connected reflection
factorizations in $G(m,p,n)$.

Douvropoulos, Lewis and Morales~\cite{DLM22a,DLM22b,DLM23} proposed to replace
transitivity, which has no natural analogue for a general reflection group, by
\emph{fullness}: a reflection factorization is full if its factors generate the whole
group. In~\cite{DLM22a} they express the exponential generating function of full
reflection factorizations of an arbitrary element of $G(m,p,n)$, counted by length,
through the corresponding series for $S_n$ and for the cyclic group of order $m/p$;
in~\cite{DLM22b,DLM23} they study parabolic quasi-Coxeter elements and prove a uniform
formula, generalizing Hurwitz's, for the number of minimum-length full reflection
factorizations of such elements in any well-generated complex reflection group. Two
differences with the present paper should be stressed. First, the ``$W$-Hurwitz
numbers'' of~\cite{DLM22a} count \emph{full} factorizations, whereas the Hurwitz numbers
considered here count all factorizations with a prescribed number of reflections of each
type; the two are related by inclusion--exclusion over reflection subgroups,
see~\cite[(3.2)]{DLM22a}. Second, the groups $G(m,p,n)$ with $1<p<m$, which are the main
subject of this paper, are not well generated~\cite[2.7]{LT09}, and therefore lie
outside the scope of~\cite{DLM22b,DLM23}.

\subsection{Wreath products and the passage to \texorpdfstring{$G(m,p,n)$}{G(m,p,n)}}

The groups $G(m,1,n)\cong\Integer/m\Integer\wr S_n$ have a Hurwitz theory closely
parallel to that of $S_n$. Zhang and Zhou~\cite{ZZ12} introduced wreath Hurwitz numbers,
described the monodromy of the corresponding coverings with a
$\Integer/m\Integer$-action, derived coloured cut-and-join equations and related the
generating functions to the 2-Toda hierarchy. In~\cite{FGK24}, the Hurwitz numbers of
$G(m,1,n)$ were studied with a separate time variable for each conjugacy class of
reflections: the transposition-like reflections, and the diagonal reflections of each
colour. The corresponding cut-and-join operators decouple, after a discrete Fourier
transform in the colour variables, into sums of classical cut-and-join operators and
Euler fields; as a consequence, the generating function is an $m$-parameter family of
KP $\tau$-functions and admits an ELSV-type formula.

The present paper extends this picture from $G(m,1,n)$ to $G(m,p,n)$. The group
$G(m,p,n)$ is a normal subgroup of $G(m,1,n)$ with cyclic quotient of order $p$, and the
main new phenomenon is the behaviour of conjugacy classes under this restriction,
determined by Read~\cite{R77}: a conjugacy class of $G(m,1,n)$ contained in $G(m,p,n)$
either remains a single class, or splits into several conjugacy classes of $G(m,p,n)$
which are permuted cyclically by conjugation with an element of
$G(m,1,n)\setminus G(m,p,n)$. A similar passage from $G(m,1,n)$ to $G(m,p,n)$ occurs for other
algebras attached to these groups~\cite{Tan97,BC14}. Finally, for the groups $G(m,m,n)$ we rely on the ribbon
decompositions of Burman and the first author~\cite{BF24}, which model (twisted) Hurwitz numbers by
gluing ribbons to surfaces with boundary; the Hurwitz numbers of $B_n=G(2,1,n)$ and
$D_n=G(2,2,n)$, including their relation to ribbon decompositions, were studied
in~\cite{Fes23}.

\subsection{Hurwitz numbers of \texorpdfstring{$G(m,p,n)$}{G(m,p,n)}}

Fix positive integers $m,p,n$ with $p\mid m$, and let $w=m/p$. Recall that $G(m,p,n)$ is a
normal subgroup of index $p$ in $G(m,1,n)\cong\Integer/m\Integer\wr S_n$, and that the
conjugacy classes $C_{\overline\lambda}$ of $G(m,1,n)$ are indexed by $m$-coloured
partitions $\overline\lambda$ of $n$, which record the lengths and colours of the cycles
(Section~\ref{Section:Prelim}). The reflections of $G(m,p,n)$ form the class $\mathcal R$
of transposition-like reflections and, when $p<m$, the classes $\mathcal L^{pj}$,
$1\le j\le w-1$, of diagonal reflections multiplying one coordinate by $e^{2\pi ipj/m}$.

For $\mathbf n=(n_0,\dots,n_{w-1})$ with $M=n_0+\dots+n_{w-1}$, and for an $m$-coloured
partition $\overline\lambda$ with $C_{\overline\lambda}\subset G(m,p,n)$, the Hurwitz
number $h^{G(m,p,n)}_{\mathbf n,\overline\lambda}$ is $1/(m^nn!)$ times the number of
sequences $(\sigma_1,\dots,\sigma_M)$ of reflections of $G(m,p,n)$ such that $n_0$ of
them belong to $\mathcal R$, $n_j$ of them belong to $\mathcal L^{pj}$ for
$1\le j\le w-1$, and $\sigma_1\cdots\sigma_M\in C_{\overline\lambda}$
(Definition~\ref{Def:HurwNumb}). Their generating function is
\[
    \mathcal H^{G(m,p,n)}(\beta_0,\dots,\beta_{w-1},\mathbf q)
    =\sum_{\mathbf n}\sum_{\overline\lambda}
    \frac{h^{G(m,p,n)}_{\mathbf n,\overline\lambda}}{n_0!\cdots n_{w-1}!}\,
    \mathbf q_{\overline\lambda}\,\beta_0^{n_0}\cdots\beta_{w-1}^{n_{w-1}},
\]
where $\mathbf q_{\overline\lambda}=q^{(0)}_{\lambda_0}\cdots q^{(m-1)}_{\lambda_{m-1}}$
is the monomial attached to $\overline\lambda$ in~\eqref{Eq:DefIsoB}. For $p=m$ there are
no diagonal reflections, and $\mathcal H^{G(m,m,n)}$ depends on $\beta_0$ only.

In this definition $C_{\overline\lambda}$ is a conjugacy class of $G(m,1,n)$, which may be
a union of several conjugacy classes of $G(m,p,n)$. Nothing is lost by recording only
$C_{\overline\lambda}$: conjugation by an element of $G(m,1,n)\setminus G(m,p,n)$ permutes
the factorizations and the split classes simultaneously, so the factorizations are
equidistributed among the conjugacy classes of $G(m,p,n)$ contained in
$C_{\overline\lambda}$ (Remark~\ref{Rk:EqualSplit}). By definition,
$h^{G(m,p,n)}_{\mathbf n,\overline\lambda}$ is the Hurwitz number of $G(m,1,n)$
of~\cite{FGK24} in which only the diagonal reflections whose colour is divisible by $p$
are allowed. Geometrically, these numbers count $G(m,1,n)$-ramified coverings in the
sense of~\cite{ZZ12,FGK24} whose monodromy takes values in $G(m,p,n)$
(Section~\ref{Subsec:Coverings}).

\subsection{Main results}

The Hurwitz numbers are coefficients of products of the elements $\mathcal T_0$ and
$\mathcal T_j$, $1\le j\le w-1$, the sums of all reflections in $\mathcal R$ and in
$\mathcal L^{pj}$, in the centre $Z[G(m,p,n)]$ of the group algebra of $G(m,p,n)$; we write
$T_j$ for the operator of multiplication by $\mathcal T_j$ on $Z[G(m,p,n)]$. For $G(m,1,n)$
the centre has the basis of class sums $C_{\overline\lambda}$, and the operators $T_j$
become the cut-and-join operators of~\cite{FGK24}. For $G(m,p,n)$ this basis is no longer
adequate, because of the splitting of conjugacy classes~\cite{R77}: a class
$C_{\overline\lambda}\subset G(m,p,n)$ of $G(m,1,n)$ is the union of $d(\overline\lambda)$
conjugacy classes of $G(m,p,n)$, where $d(\overline\lambda)$ is the greatest common divisor
of $p$ and of the lengths and colours of the cycles of $\overline\lambda$. These classes are
permuted cyclically by the operator $\mathcal A$ of conjugation by
$\mathrm{diag}(e^{2\pi i/m},1,\dots,1)\in G(m,1,n)$, and we label them
$C^{(0)}_{\overline\lambda},\dots,C^{(d(\overline\lambda)-1)}_{\overline\lambda}$ so that
$\mathcal A$ maps $C^{(i)}_{\overline\lambda}$ to $C^{(i+1)}_{\overline\lambda}$
(Section~\ref{Section:Prelim}). The operators $T_j$ mix the split classes, but they commute
with $\mathcal A$, since $\mathcal T_j$ is central in the group algebra of $G(m,1,n)$. Our
main results describe the eigenspace decomposition of $\mathcal A$ and the action of the
operators $T_j$ on each eigenspace.

Let $\xi=e^{2\pi i/p}$ and, for $k\in\Integer/p\Integer$,
\[
    C_{\overline\lambda}\langle\xi^{-k}\rangle_p=\sum_{i=0}^{p-1}\xi^{-ik}\,
    C^{(i)}_{\overline\lambda},
\]
the index $i$ being read modulo $d(\overline\lambda)$. This is the discrete Fourier
transform of the split class sums with respect to the cyclic action of $\mathcal A$, and
$\mathcal A$ multiplies it by $\xi^k$. Set $\mathfrak p_k=p/\gcd(p,k)$. If $\kappa$ divides
all colours and all cycle lengths of $\overline\lambda$, we write $\overline\lambda/\kappa$
for the coloured partition obtained by dividing them by $\kappa$; it indexes a conjugacy
class of $G(m/\kappa,1,n/\kappa)$.

\begin{introthm}\label{IThm:Eigen}
    \begin{enumerate}
        \item $Z[G(m,p,n)]=V_0\oplus V_1\oplus\dots\oplus V_{p-1}$, where the
        $\xi^k$-eigenspace $V_k$ of $\mathcal A$ has basis
        $\{C_{\overline\lambda}\langle\xi^{-k}\rangle_p:\mathfrak p_k\mid
        d(\overline\lambda)\}$, and $C_{\overline\lambda}\langle\xi^{-k}\rangle_p=0$ when
        $\mathfrak p_k\nmid d(\overline\lambda)$.
        \item If $V_k\neq0$, the map
        $\varphi_k\colon V_k\to Z[G(m/\mathfrak p_k,1,n/\mathfrak p_k)]$,
        $C_{\overline\lambda}\langle\xi^{-k}\rangle_p\mapsto
        C_{\overline\lambda/\mathfrak p_k}$, is injective; its image is spanned by the
        class sums $C_{\overline\mu}$ such that $\gcd(p,k)$ divides the total colour of
        $\overline\mu$.
        \item Each $T_j$ preserves $V_k$, and
        $\varphi_k\circ T_j=\pi_{\mathfrak p_k}(T_j)\circ\varphi_k$ on $V_k$. Here
        $\pi_\kappa(T_j)$ is the operator on $Z[G(m/\kappa,1,n/\kappa)]$ obtained from
        multiplication by $\mathcal T_j$ in $Z[G(m,1,n)]$ by transporting its structure
        constants along $\overline\lambda\mapsto\overline\lambda/\kappa$ and discarding the
        classes that are not divisible by $\kappa$.
    \end{enumerate}
\end{introthm}

These statements are Proposition~\ref{Prop:EigenBase}, Proposition~\ref{Prop:Phi} and
Theorem~\ref{Th:CJTh1}, with $\pi_\kappa(T_j)$ defined in Definition~\ref{Def:ProjT}.
Thus every eigenspace of $\mathcal A$ is a subspace of the centre of a smaller wreath product,
on which the reflection operators of $G(m,p,n)$ become \emph{projected cut-and-join
operators}. The proof rests on a description of how a single reflection changes the
labelling of the split classes (Proposition~\ref{Prop:RefShift}), from which we compute the
action of $T_0$ on split class sums (Corollary~\ref{Lem:T0OnSplit}). Note that $V_k\neq0$
exactly when $\mathfrak p_k$ divides $\gcd(n,p)$, which is the order of $\mathcal A$
(Lemma~\ref{Lem:OrderA}).

The projected operators are explicit on the polynomial side. Under the isomorphism
$\Theta\colon Z[G(m,1,n)]\to\Complex[\mathbf q]_n$, $C_{\overline\lambda}\mapsto
\mathbf q_{\overline\lambda}$, multiplication by the class sums of $\mathcal R$ and of
$\mathcal L^c$, $1\le c\le m-1$, becomes the differential operators $\mathcal{CJ}_0$ and
$\mathcal{CJ}_c$ of~\cite{FGK24}, recalled in~\eqref{Eq:CJ_0Recall}--\eqref{Eq:CJ_kRecall}:
$\mathcal{CJ}_0$ is a coloured version of the cut-and-join operator $\mathcal{CJ}$, while
$\mathcal{CJ}_c$ is a first-order operator which shifts colours by $c$. Computing the
projections of these operators (Proposition~\ref{Prop:ProjCJExplicit}), we obtain the
cut-and-join operators on each eigenspace.

\begin{introthm}\label{IThm:Proj}
    Let $V_k\neq0$, and let $\mathcal{CJ}_c$ denote the cut-and-join operators of
    $G(m/\mathfrak p_k,1,n/\mathfrak p_k)$. Under the embedding $\Theta\circ\varphi_k$ of
    $V_k$ into $\Complex[\mathbf q]_{n/\mathfrak p_k}$, the operator $T_0$ acts on $V_k$ as
    $\mathfrak p_k^2\,\mathcal{CJ}_0(\tilde{\mathbf q})$, where
    $\mathcal{CJ}_0(\tilde{\mathbf q})$ denotes $\mathcal{CJ}_0$ written in the variables
    $\tilde q^{(\alpha)}_i=q^{(\alpha)}_i/\mathfrak p_k$, and $T_j$, $1\le j\le w-1$, acts
    as $\mathfrak p_k\,\mathcal{CJ}_{pj/\mathfrak p_k}$.
\end{introthm}

For $k=0$ we have
$\mathfrak p_0=1$: no rescaling occurs, $\varphi_0$ identifies $V_0$ with the span of the
class sums of $G(m,1,n)$ contained in $G(m,p,n)$, and $T_0$, $T_j$ act on it as the
cut-and-join operators $\mathcal{CJ}_0$, $\mathcal{CJ}_{pj}$ of $G(m,1,n)$ itself
(Corollary~\ref{Cor:CJTransfer}).

This case is the one relevant for the Hurwitz numbers. The identity of $G(m,p,n)$ lies
in $V_0$, and the operators $T_j$ preserve $V_0$; hence only $V_0$ contributes to the
generating function (Remark~\ref{Rem:V0only}), in accordance with the equidistribution of
the Hurwitz numbers among split classes. Let $\mathfrak{CJ}_0,\dots,\mathfrak{CJ}_{w-1}$ be
the operators assembled from all the eigenspaces in~\eqref{Eq:DefBigCJ}. On the span
$\Complex[\mathbf q]^{(p)}_n$ of the monomials $\mathbf q_{\overline\lambda}$ with
$C_{\overline\lambda}\subset G(m,p,n)$, see~\eqref{Eq:DefQp}, which contains
$\mathcal H^{G(m,p,n)}$, they are given by $\mathfrak{CJ}_0=\mathcal{CJ}_0$ and
$\mathfrak{CJ}_j=\mathcal{CJ}_{pj}$.

\begin{introthm}\label{IThm:CJ}
    For $j=0,\dots,w-1$,
    \[
        \pder{\mathcal H^{G(m,p,n)}}{\beta_j}=\mathfrak{CJ}_j\,\mathcal H^{G(m,p,n)},
    \]
    and $\mathcal H^{G(m,p,n)}$ is obtained by applying
    $\exp\bigl(\beta_0\mathcal{CJ}_0+\sum_{j=1}^{w-1}\beta_j\mathcal{CJ}_{pj}\bigr)$ to the
    homogeneous component of degree $n$ of $e^{q^{(0)}_1}$.
\end{introthm}

See Theorem~\ref{Th:CJEquation} and Corollaries~\ref{Cor:exp(p1)Gm}
and~\ref{Cor:CJTransfer}. In other words, the generating function of $G(m,p,n)$ is obtained
from that of $G(m,1,n)$ by setting to zero the times of the diagonal reflections whose
colour is not divisible by $p$. Through the change of variables of~\cite{FGK24}, a discrete
Fourier transform in the colours, the operators $\mathcal{CJ}_0$ and $\mathcal{CJ}_{pj}$
become sums of classical cut-and-join operators and Euler fields in independent sets of
variables. As a result, the total generating function
$\mathcal H^{G(m,p)}=\sum_{n\ge0}\mathcal H^{G(m,p,n)}$ is a product of $m$ rescaled copies
of the classical generating function of simple Hurwitz numbers
(Theorem~\ref{Th:Factorization}), from which it inherits the KP hierarchy
(Corollary~\ref{Th:HGpsolKP}) and an ELSV-type expression through Hodge integrals
(Theorem~\ref{Th:ELSV}). Finally, for $G(m,m,n)$ we describe the Hurwitz numbers through
ribbon decompositions, in the sense of~\cite{BF24}, of surfaces with a free action of
$\Integer/m\Integer$ (Theorem~\ref{Th:Ribbon}).

\subsection{The other eigenspaces}

The eigenspaces $V_k$ with $k\neq0$, and with them the smaller wreath products and the
constants of Theorem~\ref{IThm:Proj}, do not contribute to the Hurwitz numbers considered
above, because the initial condition, the identity element, is invariant under
$\mathcal A$. They are needed as soon as the initial ramification is itself prescribed by
a conjugacy class of $G(m,p,n)$. For factorizations
$\sigma_0\sigma_1\cdots\sigma_M=\sigma_\infty$ in which $\sigma_0$ and $\sigma_\infty$ lie
in given split classes, the count depends only on the relative position of the two split
classes, and Theorems~\ref{IThm:Eigen} and~\ref{IThm:Proj} express this dependence through
cut-and-join evolutions in the groups $G(m/\mathfrak p_k,1,n/\mathfrak p_k)$. We do not
pursue these double Hurwitz numbers here.

\subsection{Organization of the paper}

Section~\ref{Section:Prelim} recalls the groups $G(m,1,n)$, their embedding into $S_{mn}$
and their conjugacy classes, and then turns to $G(m,p,n)$: Read's description of the split
classes and the invariant $a$. Section~\ref{Sec:CJGmpn} contains the main results. After
recalling the cut-and-join operators of $G(m,1,n)$ (Section~\ref{Subsec:CJGm1n}), we
construct the eigenspace decomposition (Section~\ref{Subsec:EigenA}), compute the action
of a single reflection on split class sums (Section~\ref{Subsec:ReflSplit}), prove
Theorem~\ref{IThm:Eigen} (Section~\ref{Subsec:CJMain}), and compute the projected
cut-and-join operators, proving Theorem~\ref{IThm:Proj} (Section~\ref{Subsec:CJPoly}). Section~\ref{Sec:Hurwitz} is devoted
to the Hurwitz numbers: the generating function and the cut-and-join equation, the KP
hierarchy, ramified coverings, and the ELSV-type formula. Section~\ref{Sec:Ribbon} treats
the groups $G(m,m,n)$ and their ribbon decompositions.
	
	\section{Preliminaries}\label{Section:Prelim}
	\subsection{The reflection groups \texorpdfstring{$G(m,1,n)$}{G(m,1,n)} and their conjugacy classes}
	In this subsection we recall and follow closely results obtained in \cite{FGK24}.
	Let $V=\Complex^n$ be a complex vector space of dimension $n$ equipped with
	the standard Hermitian inner product. A \textit{reflection} in $V$ is a unitary 
	automorphism of $V$ of finite order with exactly $n-1$ eigenvalues
	equal to 1. A finite subgroup  $W \subset GL(V)$ is called a 
	\textit{complex reflection group} if it is generated by reflections. 
	
	Let $m,n$ be two positive integers.
	The infinite family of complex reflection groups $G(m,1,n)$ indexed by these integers
	is described in terms of matrices as follows
	
	$$
	G(m,1,n)\bydef \left\{
	\begin{array}{ll}
		& 
		n\times n\ \mbox{monomial matrices whose non-zero entries} \\
		& 
		\mbox{are $m^{th}$ roots of unity.} \\
	\end{array}
	\right\}.
	$$  
	
	A natural way to represent the elements of $G(m,1,n)$ 
	is in terms of a wreath product see \cite{ST54,DLM22a,DLM22b,DLM23}
	for details. Namely,
	given an element $z$ in $G(m,1,n)$, one can encode it
	by a pair $[u;g]$ with $u\in S_n$ and 
	$g=(g_1,\dots,g_n)\in (\Integer/ m\Integer)^n$ as follows:
	for $k= 1,\dots, n$ the non-zero entry in column $k$ of $z$ is in row 
	$u(k)$, and the value of the entry is $\exp(\frac{2i\pi g_k}{m})$.
	The product rule reads 
	
	\begin{equation}
		[u;g]\cdot[v;b]= [uv;v(g) +b] \ \text{where} \ v(g)=(g_{v(1)},\dots,g_{v(n)}).
	\end{equation}
	
	This shows that $G(m,1,n)$ is isomorphic to the wreath product $\Integer/m\Integer
	\wr S_n$ where $S_n$ is the permutation group on $n$ elements. In particular this
	provides a way to describe conjugacy classes.
	Denote $\Lambda$ to be the set of all partitions $\Lambda = \cup_{i \ge 0}\{\lambda\ |\ \lambda \vdash i\}$. 
	An \emph{$m$-coloured partition} of $n$ is a map $\mathbb Z / m\mathbb Z \to \Lambda$ whose
	values have total size $n$.
	A pair $[u;g]$ with $u\in S_n$ and
	$g=(g_1,\dots,g_n)\in (\Integer/ m\Integer)^n$ defines an $m$-coloured partition as follows:
	the image of the element $r\in \mathbb Z /m \mathbb Z$ is the partition formed by the lengths
	of those cycles $(i_1\ldots i_k)$ of $u\in S_n$ whose \emph{colour}
	$g_{i_1} + \ldots + g_{i_k}$ equals $r$. The constructed $m$-coloured partition determines
	the conjugacy class of $[u;g]$: two pairs are conjugate if and only if the
	corresponding coloured partitions coincide.
	
	We adopt the following notation for $m$-coloured partitions: for an $m$-tuple of partitions
	$\lambda_0,\ldots,\lambda_{m-1}\in \Lambda$ write $\bar \lambda = \lambda_0|\ldots|\lambda_{m-1}$ for the map 
	$$\bar \lambda \colon \begin{matrix}\mathbb Z/m \mathbb Z \to \Lambda \\ r \mapsto \lambda_r\end{matrix}.$$
	
	Reflections in $G(m,1,n)$ have two special families:
	\begin{itemize}
		\item reflections $R_{jk}^{(\alpha)}$ of order 2, that fix the hyperplane
		$x_k=\exp(2\alpha\pi i/m) x_j$ for $1\leq j<k \leq n$ and 
		$\alpha=0,1,\dots,m-1$. In the wreath product notation 
		$R_{jk}^{(\alpha)} =  [(j,k);0,\dots,0,\alpha,0,\dots,0,-\alpha,0,\dots,0]$	
		\item reflections $L_i^\alpha$ of order dividing $m$, which fix the hyperplane
		$x_i=0$ for $i=1,\dots,n$ and $\alpha=1,\dots,m-1$, and in the wreath
		product notation $L_i^\alpha = [(id);0,\dots,0,\alpha,0,\dots,0]$
	\end{itemize}
	
	Recall now the embedding of $G(m,1,n)$ into $S_{mn}$ introduced in \cite{FGK24}.
	Let the permutation of order $m$
	\begin{equation}
		\begin{aligned}
			\tau\bydef & (1\ n+1\ 2n+1\dots(m-1)n+1)(2 \ n+2\ 2n+2
			\dots(m-1)n+2)\dots\\
			&(n\ n+n\ 2n+n\ \dots(m-1)n+n)
		\end{aligned}
	\end{equation}
	
	\begin{proposition}\label{Prop:Embedding}
		There exists an embedding $\Psi: G(m,1,n) \hookrightarrow S_{mn}$
		such that
		$\Psi(R_{ij}^{(\alpha)})=(i\ \tau^\alpha(j))(\tau(i)\ \tau^{\alpha+1}(j))\dots
		(\tau^{m-1}(i)\ \tau^{\alpha-1}(j))$ for $\alpha=0,\dots m-1$ and 
		$\Psi(L_i^\alpha)=(i\ \tau(i)\dots \tau^{m-1}(i))^\alpha$, where
		the power of $\alpha$ means multiplication of the permutation
		by itself $\alpha$ times.
		The image of $\Psi$ is the centralizer of $\tau$

		\begin{equation}
			\Psi(G(m,1,n)) = \{\sigma \in S_{mn} \mid \sigma\tau = \tau\sigma\}
			\bydef \text{Cent}(\tau).
		\end{equation}
	\end{proposition}
	
	This embedding allows an equivalent description of the conjugacy classes 
	of $G(m,1,n)$ which is convenient for our purpose. In \cite{FGK24} we called
	a $\beta_0$-cycle of length $j$ a permutation $\sigma$ in $S_{mn}$ having the following cycle
	structure: 
	\begin{equation}
		\sigma = (a_1\ a_2\ \dots\ a_j)(\tau(a_1)\ \tau(a_2)\ \dots\ \tau(a_j))\dots(\tau^{m-1}(a_1)\ 
		\tau^{m-1}(a_2)\ \dots\ \tau^{m-1}(a_j))
	\end{equation}
	where $a_1,\dots,a_j$ lie in pairwise distinct $\tau$-orbits.
	It was shown that a $\beta_0$-cycle of length $j$
	belongs to the conjugacy class $C_{1^{n-j}j|\emptyset|\dots|\emptyset}$.
	
	In a similar fashion, fix an integer $\alpha$ in $\{1,\dots,m-1\}$ and denote by $k$ the first integer such that 
	$k\alpha\mod m = 0$. Denote also by $g:= \gcd(m,\alpha)-1$.
	Then a $\beta_\alpha$-cycle of length $j$ is defined as a permutation
	having $gcd(m,\alpha)$ cycles of the following form:
	
	\begin{gather}
		\sigma = (a_1\ \dots\ a_j\ \tau^\alpha(a_1)\ \dots\ 
		\tau^\alpha(a_j)\dots \tau^{(k-1)\alpha}(a_1)\ \dots\ 
		\tau^{(k-1)\alpha}(a_j))\\
		(\tau(a_1)\ \dots\ \tau(a_j)\ \tau^{\alpha+1}(a_1)\ \dots\ 
		\tau^{\alpha+1}(a_j)\dots \tau^{(k-1)\alpha+1}(a_1)\ \dots\ 
		\tau^{(k-1)\alpha+1}(a_j))\\
		\vdots\\
		(\tau^{g}(a_1)\ \dots\ \tau^{g}(a_j)\ \tau^{(\alpha+g)}(a_1)\ \dots\ 
		\tau^{(\alpha +g)}(a_j)\dots \tau^{(k-1)\alpha+g}(a_1)\ \dots\ 
		\tau^{(k-1)\alpha+g}(a_j))
	\end{gather} 
	
	Similarly to $\beta_0$-cycle of length $j$, a $\beta_\alpha$-cycle of length $j$ belongs
	to the conjugacy class $C_{1^{n-j}|\emptyset|\dots|[j]|\emptyset|\emptyset}$ where
	the none empty entry is in position $\alpha$.
	Finally let $\overline{\lambda}=\lambda_0|\dots|\lambda_{m-1}$ a $m-$coloured
	partition, an element $x\in G(m,1,n)$ belongs to the conjugacy class
	$C_{\overline{\lambda}}$ if its cycle decomposition has $\beta_\alpha$-cycles of
	structure $\lambda_\alpha$ for $\alpha=0,\dots,m-1$.
	
	A $\beta_\alpha$-cycle of length $j$ is defined by the sequence $(a_1\ \dots\ a_j)$, and the cycle type $\beta_\alpha$. For the length of the paper, we will denote $(a_1\ \dots\ a_j)_\alpha$ the corresponding $\beta_\alpha$-cycle of length $j$.

	\begin{definition} \label{def:barity}
		For any element $k\in \{1, \ldots, nm\}$ we call the barity $b(k):=\lfloor \frac{k-1}{n}\rfloor$ the number of times one needs to apply $\tau$ to a number from $1$ to $n$ to get $k$. In other words, the barity of $k$ is the unique integer $\alpha \in \{0, \ldots, m-1\}$ such that $\tau^{-\alpha}(k) \in \{1, \ldots, n\}$.
	\end{definition}

	From now on, we will work with the group $G(m,1,n)$ (and, subsequently, $G(m,p,n)$) seen as a subgroup of $S_{nm}$ via the embedding $\Psi$ from Proposition \ref{Prop:Embedding}. In particular, we will use the cycle structure of elements in $G(m,1,n)$ as permutations in $S_{nm}$ to describe their conjugacy classes.

	\begin{example}
		In $\Integer/6\Integer\wr S_n$ 
		$$\tau = (1\ n+1\dots 5n+1)\dots(n\ 2n\dots 6n)$$
		and let $a\bydef (a_1,\dots, a_k)$ with $a_1,\dots,a_k$ in pairwise distinct
		$\tau$-orbits. Then we have the following possible $\beta_\alpha$-cycles:
		\begin{itemize}
			\item $\beta_0-$cycle: $(a)(\tau(a))\dots(\tau^5(a)) = (a)_0$ 
			\item  $\beta_1$-cycle: $(a,\tau(a),\tau^2(a),\dots,\tau^5(a)) = (a)_1$ 
			\item  $\beta_2$-cycle: $(a,\tau^2(a),\tau^4(a))(\tau(a),\tau^3(a),\tau^5(a)) = (a)_2$ 
			\item $\beta_3-$cycle: $(a,\tau^3(a))(\tau(a),\tau^4(a))(\tau^2(a),\tau^5(a)) = (a)_3$ 
			\item  $\beta_4$-cycle: $(a,\tau^4(a),\tau^2(a))(\tau(a),\tau^5(a),\tau^3(a)) = (a)_4$ 
			\item  $\beta_5$-cycle: $(a,\tau^5(a),\tau^4(a),\dots,\tau(a)) = (a)_5$ 
		\end{itemize}
	\end{example}

	\subsection{The reflection groups \texorpdfstring{$G(m,p,n)$}{G(m,p,n)} and their conjugacy classes}
	
	Similarly to the family of complex reflection groups $G(m,1,n)$,
	let now $m,n,p$ be three positive integers where $p$ divides $m$.
	The infinite family of complex reflection groups $G(m,p,n)$ indexed by these integers
	is described in terms of matrices as follows
	
	\[
	G(m,p,n)\bydef \left\{
	\begin{array}{ll}
		& n\times n\ \mbox{monomial matrices whose non-zero entries} \\
		& \mbox{are $m^{\text{th}}$ roots of unity with product a $\frac{m}{p}$th root of unity.} \\
	\end{array}
	\right\}.
	\]
	
	The corresponding (under the isomorphism $G(m,1,n) \cong \mathbb{Z}/m\mathbb{Z} \wr S_n$) isomorphic subgroup in $\mathbb{Z}/m\mathbb{Z} \wr S_n$ can be described as the group of elements $[u; (g_1, \ldots, g_n)]$ such that $p~|~g_1 + \ldots + g_n$. Indeed, the non-zero entries of the matrix corresponding to $[u;g]$ are $\exp(\frac{2i\pi g_k}{m})$, $k=1,\dots,n$, and their product $\exp\bigl(\frac{2i\pi(g_1+\dots+g_n)}{m}\bigr)$ is an $\frac mp$-th root of unity if and only if $p\mid g_1+\dots+g_n$.
	\begin{definition}
	Let $\sigma \in G(m,1,n)$, and let $\sigma_1\dots\sigma_t$ the cycle decomposition of $\sigma$
	into disjoint $\beta_\alpha$-cycles. Denote by $\mathfrak{B}(\sigma_i) = \alpha$ the type of
	$\beta_\alpha$-cycle that $\sigma_i$ is, and by $\mathfrak{B}(\sigma)$ the sum of the $\mathfrak{B}(\sigma_i)$,
	called the \emph{total colour} of $\sigma$; for $\sigma=[u;g]$ one has
	$\mathfrak B(\sigma)=g_1+\dots+g_n$. The total colour only depends on the conjugacy class of
	$\sigma$, and for an $m$-coloured partition $\overline\lambda=\lambda_0|\dots|\lambda_{m-1}$
	we write $\mathfrak B(\overline\lambda)=\sum_{\alpha}\alpha\,\ell(\lambda_\alpha)$, where
	$\ell(\lambda_\alpha)$ is the number of parts of $\lambda_\alpha$, for the common value of
	$\mathfrak B(\sigma)$, $\sigma\in C_{\overline\lambda}$.
		\end{definition}
	The description of the normal subgroups $G(m,p,n)$
	of $G(m,1,n)$ can be restated in these terms as
	\begin{equation}\label{Eq:G(mpn)}
		G(m,p,n)\bydef \Bigl\{~~
		\sigma\in G(m,1,n)\ |\ \mathfrak{B}(\sigma_1) + \dots +\mathfrak{B}(\sigma_t)
		\equiv 0 \mod p
		~~\Bigr\}.
	\end{equation}
	
	For the the purpose of the paper, introduce the convenient notations
	\begin{equation}\label{Eq:rij}
		r^{(\alpha)}_{ij}
		\bydef (i\ \tau^\alpha(j))(\tau(i)\ \tau^{\alpha+1}(j))\dots
		(\tau^{m-1}(i)\ \tau^{\alpha-1}(j)) 
	\end{equation}  
	
	for all $1 \le i \ne j \le mn, i \not\equiv j \mod{n}$. So if $1 \le i < j \le n$ then 
	$$r_{ij}^{(\alpha)} =r_{\tau(i),\tau(j)}^{(\alpha)}=\dots =
	r_{\tau^{m-1}(i),\tau^{m-1}(j)}^{(\alpha)} = \Psi(R_{ij}^{(\alpha)}).$$
    We henceforth write every reflection in its canonical form \(r_{ij}^{(\alpha)}\), where \(1\leq i<j\leq n\) and \(0\leq\alpha<m\).
	
	Denote as well 
	
	\begin{equation}\label{Eq:li}
		\ell_i^c \bydef (i\ \tau(i)\dots \tau^{m-1}(i))^c
	\end{equation}
	for all $1 \le i \le mn$ and $c=1,\dots,m-1$;
	giving $\ell_i^{c} = \ell_{\tau(i)}^{c}=\dots=
	\ell_{\tau^{m-1}(i)}^{c}= \Psi(L_i^c)$ if $i \le n$.
	
	We now describe the conjugacy classes of $G(m,p,n)$. Their description
	has been done in the work of E. W. Read \cite{R77}, we use the language developed in 
	this section in order to reformulate the results of Read.
	
	For any conjugacy class in $G(m,1,n)$ all of its representatives have the same element product. Therefore, each $G(m,1,n)$'s conjugacy class either completely belongs to $G(m,p,n)$ or does not intersect with it. The highlight is that some conjugacy classes of $G(m,1,n)$ are split in $G(m,p,n)$ while the majority of conjugacy classes stay the same as in $G(m,1,n)$. We now explain this phenomenon.

	Let $\sigma \in G(m,1,n)$, and let $\sigma_1\dots\sigma_t$ the cycle decomposition of $\sigma$
	into disjoint $\beta_\alpha$-cycles. Denote by $\mathfrak{L}(\sigma_i)$ the length
	of the cycle $\sigma_i$, by $\mathfrak{B}(\sigma_i)$ the type of the cycle $\sigma_i$ and by 
	\begin{equation}\label{Eq:Defd}
		d(\sigma)\bydef \gcd(\mathfrak{B}(\sigma_1),\dots,\mathfrak{B}(\sigma_t),
		\mathfrak{L}(\sigma_1),\dots,\mathfrak{L}(\sigma_t),p)
	\end{equation}

	In particular $d(\sigma)$ doesn't depend on $\sigma$ itself,
	but only on the coloured partition $\overline{\lambda}$ to which $\sigma$ belongs.
	Indeed all the $\mathfrak{B}(\sigma_i)$ and $\mathfrak{L}(\sigma_i)$
	are encoded into the coloured partition $\overline{\lambda}$.
	We will thus freely use the notations $d(\sigma)$ and $d(\overline{\lambda})$ depending
	on the context. Finally when there is no possible confusions, 
	we will write $d$ and not $d(\sigma)$ or $d(\overline{\lambda})$.
	
	Consider the operator $\mathcal{A}$ defined by $\mathcal{A}(\sigma) = L_1^1\sigma(L_1^1)^{-1}$ for any $\sigma \in G(m,1,n)$, where $L_1^1=[\mathrm{id};(1,0,\dots,0)]$ is the diagonal reflection multiplying the first coordinate by $\zeta_m=e^{2\pi i/m}$.

	We are now ready to state the 
	following result of Read describing conjugacy classes in $G(m,p,n)$:
	
	\begin{theorem}[Read]\label{Th:ConjClass}
		Let $\sigma\in G(m,p,n)$ and let $C_{\overline\lambda}$ be its conjugacy class in $G(m,1,n)$. Then $C_{\overline\lambda}$ is the union of exactly $d(\sigma)$ conjugacy classes of $G(m,p,n)$, namely the classes of $\sigma,\mathcal A(\sigma),\dots,\mathcal A^{d(\sigma)-1}(\sigma)$.
	\end{theorem}

    In other words, since $L_1^1$ normalizes $G(m,p,n)$, the operator $\mathcal A$ permutes the conjugacy classes of $G(m,p,n)$, and on those contained in $C_{\overline\lambda}$ it acts as a cyclic permutation of order $d(\sigma)$.

	We would like to label the conjugacy classes of $G(m,p,n)$ in a way that is compatible with the labelling of the conjugacy classes of $G(m,1,n)$. More specifically, we would like to state that the conjugacy class $C_{\overline{\lambda}}$ of $G(m,1,n)$ splits into classes $C_{\overline{\lambda}}^{(0)},\dots,C_{\overline{\lambda}}^{(d(\sigma)-1)}$ in $G(m,p,n)$. However, we do not have a predefined way to determine which class to call $C_{\overline{\lambda}}^{(0)}$.

	We would like to define an invariant on classes $C_{\overline{\lambda}}^{(i)}$ that would allow us to label them in a consistent way.

	\begin{definition}
		\label{Def:InvA}Let $\sigma \in G(m,p,n)$. Consider that $\sigma$ has cycle decomposition 
		$$
		\sigma \bydef (a_1\ \dots\ a_{j_1})_{\alpha_1} (a_{j_1+1}\ \dots\ a_{j_1+j_2})_{\alpha_2} \dots (a_{n-j_t+1}\ \dots\ a_{n})_{\alpha_t} 
		$$
		where $j_1 + \ldots + j_t = n$ and $a_{i_1} \neq \tau^k(a_{i_2})$ for all $a_{i_1}$ and $a_{i_2}$ (in other words, the numbers $a_1, \ldots, a_n$ are the reordered numbers from 1 to $n$ up to being shifted by $\tau$). Define $a(\sigma)$ to be the total barity of the cycle decomposition of $\sigma$ modulo $d(\sigma)$, that is:
		$$
		a(\sigma) \bydef \sum_{i=1}^n b(a_{i}) \mod d(\sigma)
		$$
		where $b(a_i) = \left\lfloor \frac{a_i-1}{n} \right\rfloor$ is the barity of $a_i$.
	\end{definition}

	Then:
	\begin{proposition}
		\label{Prop:InvA}The invariant $a(\sigma)$ is constant on each conjugacy class $C_{\overline{\lambda}}^{(i)}$ and takes distinct values on distinct classes. In particular, we can label the classes $C_{\overline{\lambda}}^{(i)}$ by the value of $a(\sigma)$ for $\sigma \in C_{\overline{\lambda}}^{(i)}$.
	\end{proposition}

	\begin{proof}
		We first verify that $a(\sigma)$ is well defined modulo $d(\sigma)$, i.e.\ that it is
		independent of the choice of base points $a_1,\dots,a_n$. For a single $\beta_\alpha$-cycle
		of length $\ell$ one has the identities
		$$
		(a_1\ \dots\ a_\ell)_\alpha = (\tau(a_1)\ \dots\ \tau(a_\ell))_\alpha
		= (a_2\ \dots\ a_\ell\ \tau^\alpha(a_1))_\alpha ,
		$$
		so replacing a base sequence by another admissible one changes $\sum_i b(a_i)$ by a
		multiple of the length $\mathfrak L(\sigma_i)=\ell$ (first identity, since $b(\tau(a))=b(a)+1$)
		or of the type $\mathfrak B(\sigma_i)=\alpha$ (second identity, since $b(\tau^\alpha(a))=b(a)+\alpha$).
		As $d(\sigma)$ divides every $\mathfrak L(\sigma_i)$ and every $\mathfrak B(\sigma_i)$
		by~\eqref{Eq:Defd}, the residue $a(\sigma)\bmod d(\sigma)$ is independent of the choice.

		  Let us continue with showing that $a$ is constant on conjugacy classes of $G(m,p,n)$.
		Let $\mu=[v;h]\in G(m,p,n)$ with $h=(h_1,\dots,h_n)$, and write any
		$a\in\{1,\dots,mn\}$ as $a=b(a)\,n+k$ with base $k=k(a)\in\{1,\dots,n\}$. The embedded
		action of $\mu$ is $\mu(a)=\tau^{b(a)}\mu(k)=\tau^{b(a)+h_k}(v(k))$, whence
		\begin{equation}\label{Eq:BarityShift}
			b(\mu(a)) \equiv b(a) + h_{k(a)} \pmod m .
		\end{equation}
		As $\mu$ commutes with $\tau$, conjugation carries each $\beta_\alpha$-cycle
		$(a_1\ \dots)_\alpha$ of $\sigma$ to the $\beta_\alpha$-cycle $(\mu(a_1)\ \dots)_\alpha$
		of the same length and type; hence $\mu\sigma\mu^{-1}$ has base points
		$\mu(a_1),\dots,\mu(a_n)$. The bases $k(a_1),\dots,k(a_n)$ run over $\{1,\dots,n\}$, so
		summing~\eqref{Eq:BarityShift} gives
		$$
		a(\mu\sigma\mu^{-1}) \equiv \sum_{i=1}^n b(\mu(a_i))
		\equiv \sum_{i=1}^n b(a_i) + \sum_{k=1}^n h_k
		= a(\sigma) + \mathfrak B(\mu) \pmod{d(\sigma)} ,
		$$
		where $\mathfrak B(\mu)=\sum_{k=1}^n h_k$ is the total colour of $\mu$. Since
		$\mu\in G(m,p,n)$ we have $\mathfrak B(\mu)\equiv 0\pmod p$ by~\eqref{Eq:G(mpn)}, and
		$d(\sigma)\mid p$; therefore $\mathfrak B(\mu)\equiv 0\pmod{d(\sigma)}$ and
		$a(\mu\sigma\mu^{-1})=a(\sigma)$. Thus $a$ is constant on each split class
		$C_{\overline{\lambda}}^{(i)}$.

		It remains to show that $a$ separates the split classes.
		Identity~\eqref{Eq:BarityShift} holds for any $\mu\in G(m,1,n)$. Applying it to
		$\mu=L_1^1=[\mathrm{id};(1,0,\dots,0)]$, for which $\mathfrak B(L_1^1)=1$, yields
		$$
		a(\mathcal A(\sigma)) = a\bigl(L_1^1\,\sigma\,(L_1^1)^{-1}\bigr) \equiv a(\sigma)+1 \pmod{d(\sigma)} .
		$$
		By Theorem~\ref{Th:ConjClass} the operator $\mathcal A$ permutes
		the $d(\sigma)$ classes $C_{\overline{\lambda}}^{(0)},\dots,C_{\overline{\lambda}}^{(d(\sigma)-1)}$
		cyclically; since $a$ increases by $1$ modulo $d(\sigma)$ at each application, it takes the
		$d(\sigma)$ distinct values $0,1,\dots,d(\sigma)-1$ on them. Hence $a$ separates the split
		classes, and labelling $C_{\overline{\lambda}}^{(i)}$ by $i=a(\sigma)$ is consistent.

	\end{proof}

	The definition of $a(\sigma)$ allows us to introduce a labelling of the split classes:
	\begin{definition}
		Let $\sigma \in G(m,p,n)$, and let $C_{\overline{\lambda}}$ be the conjugacy class of $G(m,1,n)$ to which $\sigma$ belongs. Then the class of $\sigma$ in $G(m,p,n)$ is denoted $C_{\overline{\lambda}}^{(a(\sigma))}$. If a class does not split, we simply denote it $C_{\overline{\lambda}}$.
	\end{definition}

	\begin{example}\label{Ex:D4}
		Let $m=p=2$ and $n=4$, so that $G(2,2,4)$ is the Weyl group of type $D_4$ and
		$\tau=(1\,5)(2\,6)(3\,7)(4\,8)$. The element
		$\sigma=(1\,2)_0(3\,4)_0=(1\,2)(5\,6)(3\,4)(7\,8)$ consists of two $\beta_0$-cycles of
		length $2$, so $d(\sigma)=\gcd(0,0,2,2,2)=2$, and by Theorem~\ref{Th:ConjClass} its
		class in $G(2,1,4)$ splits into two classes of $G(2,2,4)$. Since $L_1^1$ acts on
		$\{1,\dots,8\}$ as the transposition $(1\,5)$, the second class is represented by
		\[
			\mathcal A(\sigma)=(1\,6)(5\,2)(3\,4)(7\,8)=(1\,6)_0(3\,4)_0,
		\]
		and indeed $a(\sigma)=b(1)+b(2)+b(3)+b(4)=0$, while
		$a(\mathcal A(\sigma))=b(1)+b(6)+b(3)+b(4)=1$. By contrast, $(1\,2)_0(3)_0(4)_0$ has
		$d=\gcd(0,0,0,2,1,1,2)=1$, and its class does not split. More generally, for
		$G(2,2,n)$ one has $d(\overline\lambda)=2$ exactly when all cycles have colour $0$ and
		even length, which recovers the classical description of the conjugacy classes of
		$B_n$ that split in $D_n$.
	\end{example}

	% \begin{theorem}\label{Th:ConjClass}
	% 	Let $\sigma$ a reflection belonging to the conjugacy class 
	% 	$C_{\overline{\lambda}}$ in $G(m,1,n)$. Then if $\sigma\in G(m,p,n)$, the conjugacy
	% 	class $C_{\overline{\lambda}}$ of $G(m,1,n)$ splits into the union of 
	% 	$d(\sigma)$ conjugacy classes $ C_{\overline{\lambda}}^{(0)},\dots,
	% 	C_{\overline{\lambda}}^{(d(\sigma)-1)}$in $G(m,p,n)$ with representative
	% 	elements $\{\ell^i_1\sigma(\ell^i_1)^{-1}\ |\ i=0,\dots,d(\sigma)-1\}$. 
	% 	In particular the map  
	% 	\begin{equation}\label{Eq:MapA}
	% 		\mathcal{A}_i:\sigma \mapsto\ell^i_1\sigma(\ell^i_1)^{-1}
	% 	\end{equation}
	% 	is a bijection between the conjugacy classes $C_{\overline{\lambda}}^{(0)}$ and 
	% 	$C_{\overline{\lambda}}^{(i)}$ for any $i$.
		
	% \end{theorem}

\section{Cut-and-join for the reflection groups \texorpdfstring{$G(m,p,n)$}{G(m,p,n)}}\label{Sec:CJGmpn}

In this section we fix three positive integers $m,n,p$ with $p\mid m$, and we let
$w$ be the integer such that $wp=m$.  We construct a family
$\mathfrak{CJ}_0,\dots,\mathfrak{CJ}_{w-1}$ of cut-and-join operators acting on the
generating function $\mathcal H(\beta_0,\dots,\beta_{w-1},\mathbf q)$ for the
Hurwitz numbers of $G(m,p,n)$, and we show that on each eigenspace of the cyclic
symmetry permuting split classes they are rescaled cut-and-join operators of a smaller
wreath product. The route consists of three steps. First, we decompose
$Z[G(m,p,n)]=V_0\oplus\dots\oplus V_{p-1}$ into eigenspaces of the operator
$\mathcal A(\sigma)=L_1^1\sigma(L_1^1)^{-1}$, which cycles through split conjugacy
classes, and we embed each $V_k$ into the centre of the group algebra of a smaller
wreath product $G(m/\mathfrak p_k,1,n/\mathfrak p_k)$ (Subsection~\ref{Subsec:EigenA}).
Second, using the action of a single reflection on split class sums
(Subsection~\ref{Subsec:ReflSplit}), we show that under this embedding multiplication by
reflections becomes the \emph{projected cut-and-join}: the operator obtained from
multiplication by the same reflections in $Z[G(m,1,n)]$ by transporting its structure
constants to the smaller group and discarding the classes that are not divisible by
$\mathfrak p_k$ (Subsection~\ref{Subsec:CJMain}). Third, we compute the projected
cut-and-join operators on the polynomial side: they are cut-and-join operators of the
smaller group up to a rescaling of the variables and a constant depending on the order
of the operator, $\mathfrak p_k^{2}$ for the second-order operator $\mathcal{CJ}_0$ and
$\mathfrak p_k$ for the first-order ones (Subsection~\ref{Subsec:CJPoly}).

\subsection{Hurwitz theory for \texorpdfstring{$G(m,1,n)$}{G(m,1,n)}: recall}\label{Subsec:CJGm1n}

Hurwitz numbers and the cut-and-join for the reflection groups $G(m,1,n)$ have been studied in
\cite{FGK24}; we recall the definitions and statements we will use and refer to \cite{FGK24} for proofs.

    The reflections $r_{i,j}^{(k)}$ form the conjugacy
	class $C_{1^{n-2}2|\emptyset|\dots|\emptyset}$ that we denote $\mathcal{R}$, and for
	$c=1,\dots,m-1$ the reflections $\ell_i^c$ form the conjugacy class
	$C_{1^{n-1}|\emptyset|\dots|1|\emptyset|\dots|\emptyset}$,
	with the part $1$ in position $c$, that we denote $\mathcal{L}^c$.
Denote by
\begin{equation}\label{Eq:DefT0Gm1n}
    \mathcal T_0 \;:=\; \sum_{\substack{1 \le i < j \le n\\ 0\le k\le m-1}}
            r_{ij}^{(k)}
    \;=\; \#\mathcal R \cdot \mathcal C_{1^{n-2}2|\emptyset|\dots|\emptyset}
\end{equation}
and for $k=1,\dots,m-1$
\begin{equation}\label{Eq:DefTkGm1n}
    \mathcal T_k \;:=\; \frac1m \sum_{1 \le i \le mn} \ell_i^{\,k}
    \;=\; \#\mathcal L^{k}\cdot \mathcal C_{1^{n-1}|\emptyset|\dots|1|\emptyset|\dots|\emptyset}
\end{equation}
the sums of the corresponding reflections, the reflections $r^{(k)}_{ij}$ being written in
their canonical form and the factor $\frac1m$ in $\mathcal T_k$ accounting for the relations
$\ell_i^k = \ell_{\tau(i)}^k=\dots=\ell_{\tau^{m-1}(i)}^k$.
Each $\mathcal T_k$ lies in $Z[G(m,1,n)]$, hence defines a linear operator
$T_k\colon Z[G(m,1,n)]\to Z[G(m,1,n)]$ of multiplication by $\mathcal T_k$.
The operators $T_0,\dots,T_{m-1}$ pairwise commute.

	Recall now the polynomial side setup from \cite{FGK24}:
    
    Consider a ring of polynomials 
	$\Complex[\mathbf{q}]\bydef\Complex[q^{(0)},q^{(1)},\dots,q^{(m-1)}]$
	where $q^{(i)} = (\frac{q^{(i)}_1}{m}, \frac{q^{(i)}_2}{m^2}, \dots)$,
	(by abuse of notation we drop the factors in front of the variables and
	write $(q^{(i)}_1, {q^{(i)}_2}, \dots)$ instead) are $m$
	infinite sets of variables. The ring is graded by the total degree
	where one assumes $\deg q^{(i)}_k =k$ for all $k=1,2,\dots$.
	Finally the linear
	map $\Theta$ defined by
	\begin{equation}\label{Eq:DefIsoB}
		\Theta(\mathcal{C}_{\overline{\lambda}}) = \mathbf{q}_{\overline{\lambda}} 
		\bydef q^{(0)}_{\lambda_0}q^{(1)}_{\lambda_1}\cdots q^{(m-1)}_{\lambda_{m-1}},
	\end{equation}
	where $q^{(\alpha)}_{\lambda_\alpha}=q^{(\alpha)}_{\lambda_{\alpha,1}}q^{(\alpha)}_{\lambda_{\alpha,2}}\cdots$,
	establishes an isomorphism between
	the vector spaces $Z[G(m,1,n)]$ and the
	homogeneous component $\Complex[q^{(0)},q^{(1)},\dots,q^{(m-1)}]_n$ of total degree $n$.
Each $T_k$ corresponds to a differential operator
$\mathcal{CJ}_k$ on $\Complex[\mathbf q]_n$ making the diagram
\begin{equation}\label{Eq:CJViaGAlgRecall}
    \xymatrix{
        Z[G(m,1,n)] \ar[r]^{T_k} \ar[d]^{\Theta}_{\simeq} &
        Z[G(m,1,n)] \ar[d]^{\Theta}_{\simeq} \\
        \Complex[\mathbf q]_n \ar[r]_{\mathcal{CJ}_k} &
        \Complex[\mathbf q]_n
    }
\end{equation}
commute.  The explicit form of the operators $\mathcal{CJ}_k$ is given in Theorem~3.3 of \cite{FGK24}:
\begin{align}\label{Eq:CJ_0Recall}
    \mathcal{CJ}_0 &= \frac{1}{2}
        \sum_{\substack{i,j\ge 1\\ \alpha,\gamma\in\Integer/m\Integer}}
        \left( (i+j)\,q^{(\alpha)}_i q^{(\gamma)}_j \pder{}{q^{(\alpha+\gamma)}_{i+j}}
        + mij\,q^{(\alpha+\gamma)}_{i+j}\frac{\partial^2}{\partial q^{(\alpha)}_i \partial q^{(\gamma)}_j}\right), \\
    \mathcal{CJ}_k &= \sum_{\substack{i\ge 1\\ \alpha\in\Integer/m\Integer}}
        i\,q_i^{(\alpha+k)}\pder{}{q^{(\alpha)}_i}\qquad (k=1,\dots,m-1).\label{Eq:CJ_kRecall}
\end{align}

\begin{proposition}[Proposition~3.4 and Proposition~3.6 of \cite{FGK24}]\label{Pp:ChangeVar}
    Let $\zeta := \exp(2\pi i/m)$ and define the change of variables
    \begin{equation}\label{Eq:ChangeVarRecall}
        q_i^{(k)}=
\sum_{\alpha=0}^{m-1}
\zeta^{k\alpha}u_i^{(\alpha)}.
    \end{equation}
    Denote the classical cut-and-join and Euler field by
    \begin{align}
        \mathcal{CJ} &\bydef \frac{1}{2}\sum_{i,j=1}^\infty\biggl(
            (i+j)q_iq_j\pder{}{q_{i+j}}+ij\,q_{i+j}\pdertwo{}{q_i}{q_j}\biggr),
            \label{Eq:CJA}\\
        E &\bydef \sum_{i=1}^\infty i\,q_i\pder{}{q_i}.\label{Eq:Euler}
    \end{align}
    Under the substitution \eqref{Eq:ChangeVarRecall},
    \begin{align}
        \mathcal{CJ}_0 &= m(\mathcal{CJ}_{u^{(0)}}+\dots+\mathcal{CJ}_{u^{(m-1)}}),\\
        \mathcal{CJ}_k &= \sum_{\alpha=0}^{m-1}\zeta^{k\alpha}E_{u^{(\alpha)}},\qquad k=1,\dots,m-1,
    \end{align}
    where $\mathcal{CJ}_{u^{(\alpha)}}$ (resp.\ $E_{u^{(\alpha)}}$) denotes the
    operator \eqref{Eq:CJA} (resp.\ \eqref{Eq:Euler}) with $u^{(\alpha)}$ substituted
    for $q$.  
\end{proposition}

\begin{definition}\label{Def:HurwNumbG(m1n)}
			Given $M = n_0+n_1+\dots+n_{m-1}$, a sequence of reflections $(\sigma_1 \dots, \sigma_{M})$
			of the group $G(m,1,n)$ is said to have {\em profile} 
			$(\overline{\lambda},n_0,n_1,\dots,n_{m-1})$ if
			$\#\{s \mid \sigma_s \in {\mathcal R}\} = n_0$, $\#\{s \mid
			\sigma_s\in {\mathcal L}^1\} = n_1,\dots,
			\#\{s \mid\sigma_s\in {\mathcal L}^{m-1}\} = n_{m-1}$ and $\sigma_1 \cdots
			\sigma_{M} \in C_{\overline{\lambda}}$. Denote by $\mathbf{n}\bydef(n_0,n_1,\dots,n_{m-1})$.
			The {\em Hurwitz numbers
			for the group $G(m,1,n)$}, $h^{G(m,1,n)}_{\mathbf{n},\overline{\lambda}}$, count the (normalized) number of sequences of reflections with the given profile:
			$$h^{G(m,1,n)}_{\mathbf{n},\overline{\lambda}} = \frac{1}{m^nn!}\#\{(\sigma_1, \dots, \sigma_M) \text{ is a sequence of profile
			} (\overline{\lambda},n_0,n_1,\dots,n_{m-1})\}.$$
		\end{definition}
Consider the following generating function for Hurwitz numbers of the
		group $G(m,1,n)$ :
		\begin{equation}\label{Eq:GenFunctG(m1n)}
			\mathcal{H}^{G(m,1,n)}(\beta_0,\beta_1,\dots,\beta_{m-1},\mathbf{q}) =
			 \sum_{n_0,\dots,n_{m-1}}\sum_{\overline{\lambda}}
			\frac{ h^{G(m,1,n)}_{\mathbf{n},\overline{\lambda}}}{n_0!n_1!\dots n_{m-1}!}
			\mathbf q_{\overline{\lambda}}\beta_0^{n_0}\cdots\beta^{n_{m-1}}_{m-1},
		\end{equation}
        where the variables $\beta_0,\beta_1,\dots,\beta_{m-1}$ keep track of the number of reflections in $\mathcal{R},\mathcal{L}^1,\dots,\mathcal{L}^{m-1}$
        respectively.
\begin{corollary}[Corollary~3.2 of \cite{FGK24}]\label{Cor:exp(p1)}
    Let $\mathcal H^{G(m,1)}\bydef\sum_{n\ge0}\mathcal H^{G(m,1,n)}$, with
    $\mathcal H^{G(m,1,0)}=1$. Then
    \begin{equation}\label{Eq:GenFuncGm1n}
        \mathcal H^{G(m,1)}(\beta_0,\dots,\beta_{m-1},\mathbf q)
        = e^{\beta_0\mathcal{CJ}_0+\dots+\beta_{m-1}\mathcal{CJ}_{m-1}}e^{q_1^{(0)}},
    \end{equation}
    and $\mathcal H^{G(m,1,n)}$ is the homogeneous component of degree $n$ of the right-hand
    side.
\end{corollary}

\subsection{Class sums and the eigenspace decomposition of \texorpdfstring{$Z[G(m,p,n)]$}{Z[G(m,p,n)]}}
\label{Subsec:EigenA}

Inside $G(m,p,n)$ the reflection conjugacy classes are
$\mathcal R = C_{1^{n-2}2|\emptyset|\dots|\emptyset}$ and
$\mathcal L^{pk}=C_{1^{n-1}|\emptyset|\dots|1|\emptyset|\dots|\emptyset}$ (with the
unique non-trivial part in position $pk$, for $k=1,\dots,w-1$).\footnote{These are conjugacy
classes of $G(m,1,n)$. The class $\mathcal L^{pk}$ never splits in $G(m,p,n)$, and neither does
$\mathcal R$ for $n\ge3$, since both contain cycles of length $1$. For $n=2$ and $p$ even, however,
$d(\mathcal R)=\gcd(0,2,p)=2$, so $\mathcal R$ splits into two conjugacy classes of $G(m,p,2)$;
this happens for instance for the dihedral groups $G(m,m,2)$ with $m$ even and for $G(4,2,2)$.
We still denote by $\mathcal{R}$ the set of all transposition-like reflections.}
We define
\begin{equation}\label{Eq:DefTGmpn}
    \mathcal T_0 \;:=\; \sum_{\substack{1\le i<j\le n\\ 0\le s\le m-1}}\!\!r_{ij}^{(s)},
    \qquad
    \mathcal T_k \;:=\; \frac1m\sum_{1\le i\le mn}\ell_i^{pk}\quad(k=1,\dots,w-1),
\end{equation}
the sums over the corresponding reflections; each $\mathcal T_k$ belongs to
$Z[G(m,p,n)]$ and we denote by $T_k\colon Z[G(m,p,n)]\to Z[G(m,p,n)]$ the operator of
multiplication by $\mathcal T_k$.  Note the shift of indices with respect to
Subsection~\ref{Subsec:CJGm1n}: the element $\mathcal T_0$ is the same as in
\eqref{Eq:DefT0Gm1n}, while the element $\mathcal T_k$, $k\ge1$, defined here is the element
$\mathcal T_{pk}$ of \eqref{Eq:DefTkGm1n}. Accordingly, the operators $T_0$ and $T_k$ on
$Z[G(m,p,n)]$ are the restrictions of the $G(m,1,n)$-operators $T_0$ and $T_{pk}$ to the
subspace $Z[G(m,p,n)]\subset \mathbb{C}[G(m,1,n)]$.

Recall (Theorem~\ref{Th:ConjClass}) that the class $C_{\bar\lambda}$ of $G(m,1,n)$
splits in $G(m,p,n)$ into $d(\bar\lambda)$ classes
$C_{\bar\lambda}^{(0)},\dots,C_{\bar\lambda}^{(d(\bar\lambda)-1)}$, cycled by the
conjugation operator
\[
    \mathcal A(\sigma) \;:=\; L_1^1\,\sigma\,(L_1^1)^{-1}.
\]
Because $\mathcal T_k\in Z[G(m,1,n)]$, the element $\mathcal T_k$ commutes with
$L_1^1$ inside the group algebra of $G(m,1,n)$, hence
\begin{equation}\label{Eq:ACommutes}
    \mathcal A(\mathcal T_k\sigma)
    \;=\; L_1^1\mathcal T_k\sigma(L_1^1)^{-1}
    \;=\; \mathcal T_k\,L_1^1\sigma(L_1^1)^{-1}
    \;=\; \mathcal T_k\,\mathcal A(\sigma),
\end{equation}
which means that, as linear endomorphisms of $Z[G(m,p,n)]$,
\begin{equation}\label{Eq:ATCommute}
    \mathcal A\,\circ\, T_k \;=\; T_k\,\circ\,\mathcal A,\qquad k=0,1,\dots,w-1.
\end{equation}
The eigenspaces of $\mathcal A$ are therefore $T_k$-invariant for every $k$.
We now construct an explicit eigenbasis.

\begin{remark}\label{Rk:ClassSumNotation}
    From this point on, $C_{\bar\lambda}$ and its split variants $C_{\bar\lambda}^{(i)}$
    denote both the conjugacy class (a subset of $G(m,p,n)$)
    and the corresponding \emph{normalized class sum}
	\[
        C_{\bar\lambda}^{(i)} \;\bydef\; \frac{1}{\bigl|C_{\bar\lambda}^{(i)}\bigr|}
        \sum_{g\,\in\, C_{\bar\lambda}^{(i)}} g \;\in\; Z[G(m,p,n)].
    \]
    %This is the standard identification between the centre $Z[G(m,p,n)]$ and the space
    %of class functions; no ambiguity arises in practice since in any expression
    %involving scalar multiples, sums, or linear operators on $Z[G(m,p,n)]$ the class
    %sum is intended, while in set-theoretic contexts
    %($\sigma\in C_{\bar\lambda}^{(i)}$, cardinalities, etc.) the class-as-subset
    %reading is used.
\end{remark}

\subsubsection{Eigenvectors and eigenvalues of \texorpdfstring{$\mathcal A$}{A}}

The order of $\mathcal A$ is computed in the next lemma.

\begin{lemma}\label{Lem:OrderA}
    The order of $\mathcal A$ on $Z[G(m,p,n)]$ equals $\mathfrak o := \gcd(n,p)$.
\end{lemma}
\begin{proof}
    By Theorem~\ref{Th:ConjClass} and Proposition~\ref{Prop:InvA}, $\mathcal A$ acts on
    split class sums by $C^{(i)}_{\bar\lambda}\mapsto C^{(i+1)}_{\bar\lambda}$, with indices
    modulo $d(\bar\lambda)$. Hence the order of $\mathcal A$ on $Z[G(m,p,n)]$ is the least
    common multiple of the numbers $d(\bar\lambda)$ over the coloured partitions
    $\bar\lambda$ with $C_{\bar\lambda}\subset G(m,p,n)$. Each $d(\bar\lambda)$ divides $p$
    by definition, and divides every cycle length of $\bar\lambda$, hence their sum $n$;
    so $d(\bar\lambda)\mid\gcd(n,p)$. Conversely, a single $\beta_0$-cycle of length $n$,
    such as $\sigma=(1\,2\,\dots\,n)(n+1\,\dots\,2n)\cdots$, lies in $G(m,p,n)$ and has
    $d(\sigma)=\gcd(0,n,p)=\gcd(n,p)$.
\end{proof}

\noindent
The eigenvalues of $\mathcal A$ are therefore $\mathfrak o$-th roots of unity; for
notational uniformity we encode them using a fixed primitive $p$-th root of unity
\(\xi := \exp(2\pi i/p)\).
For every coloured partition $\bar\lambda$ of $n$ such that $C_{\bar\lambda}\subset G(m,p,n)$
and every integer $k$, set
\begin{equation}\label{Eq:DefEigenvect}
    C_{\bar\lambda}\langle\xi^{-k}\rangle_p \;:=\; \sum_{i=0}^{p-1}\xi^{-ik}\,C_{\bar\lambda}^{(i)}
\end{equation}
with the index $i$ in $C_{\bar\lambda}^{(i)}$ read modulo $d(\bar\lambda)$.
Then a direct computation gives $\mathcal A(C_{\bar\lambda}\langle\xi^{-k}\rangle_p)
= \xi^k\,C_{\bar\lambda}\langle\xi^{-k}\rangle_p$.

\begin{lemma}\label{Lem:NonZeroVect}
    $C_{\bar\lambda}\langle\xi^{-k}\rangle_p = 0$ if and only if
    $p\nmid k\,d(\bar\lambda)$.
\end{lemma}
\begin{proof}
    Write $d:=d(\bar\lambda)$.  Since $d\mid p$, regroup the $p$ summands in blocks
    of $d$:
    \begin{align}
        C_{\bar\lambda}\langle\xi^{-k}\rangle_p
        &= \Bigl(\sum_{i=0}^{d-1}\xi^{-ik}C_{\bar\lambda}^{(i)}\Bigr)
          \cdot\sum_{r=0}^{p/d-1}\xi^{-rdk}.
    \end{align}
    The right factor is a geometric sum and vanishes unless $\xi^{-dk}=1$, that is
    unless $p\mid kd$.
\end{proof}

\noindent
Let $V_k\subset Z[G(m,p,n)]$ be the $\xi^k$-eigenspace of $\mathcal A$ (possibly
zero).  Setting $\mathfrak p_k:=p/\gcd(p,k)$, the condition $p\mid kd(\bar\lambda)$ in
Lemma~\ref{Lem:NonZeroVect} reads $\mathfrak p_k\mid d(\bar\lambda)$.

\begin{proposition}\label{Prop:EigenBase}
    For every $k\in\{0,1,\dots,p-1\}$,
    \begin{equation}\label{Eq:Vk}
        V_k \;=\; \mathrm{span}\!\left\{\,C_{\bar\lambda}\langle\xi^{-k}\rangle_p
            \,\Big|\,\mathfrak p_k\mid d(\bar\lambda)\right\},
        \qquad
        \dim V_k \;=\; \#\bigl\{\bar\lambda \,:\, \mathfrak p_k\mid d(\bar\lambda)\bigr\}.
    \end{equation}
    In particular, $Z[G(m,p,n)] = V_0\oplus V_1\oplus\dots\oplus V_{p-1}$.
\end{proposition}
\begin{proof}
    By Lemma~\ref{Lem:NonZeroVect} the listed vectors are exactly the non-zero
    eigenvectors of the form \eqref{Eq:DefEigenvect}.  For a single coloured
    partition $\bar\lambda$ with $d=d(\bar\lambda)$, the $d$ vectors
    $\{C_{\bar\lambda}\langle\xi^{-k}\rangle_p\}_{k:\,p\mid kd}$ are linearly
	independent as the corresponding matrix is a Vandermonde matrix with distinct roots of unity as entries; their span coincides with the span of the
    split class sums $C_{\bar\lambda}^{(0)},\dots,C_{\bar\lambda}^{(d-1)}$.
    Summing over coloured partitions and ranging $k$ over $\{0,\dots,p-1\}$
    exhausts $Z[G(m,p,n)]$.
\end{proof}

\paragraph{Example: $G(24,12,18)$.}
Here $p=12$ and $\mathfrak o=\gcd(18,12)=6$.  The possible values of $d(\bar\lambda)$
are the divisors of $\mathfrak o$, namely $1,2,3,6$.
Take the coloured partition
$\bar\lambda = [2]\,|\,\emptyset\,|\,[4,4]\,|\,\emptyset\,|\,[4,4]\,|\,\emptyset\,|\,\dots\,|\,\emptyset$
with $\beta$-types $(0,2,2,4,4)$ and lengths $(2,4,4,4,4)$, so that $d(\bar\lambda)=2$
and the class splits into two parts $C_{\bar\lambda}^{(0)}, C_{\bar\lambda}^{(1)}$.
Then
\begin{equation}\label{Eq:Comput1}
    C_{\bar\lambda}\langle\xi^{-k}\rangle_{12}
    = \bigl(C_{\bar\lambda}^{(0)}+\xi^{-k}\,C_{\bar\lambda}^{(1)}\bigr)
      \bigl(1+\xi^{-2k}+\xi^{-4k}+\xi^{-6k}+\xi^{-8k}+\xi^{-10k}\bigr).
\end{equation}
The geometric factor on the right vanishes unless $12\mid 2k$, i.e.\ $k\in\{0,6\}$, in
agreement with Lemma~\ref{Lem:NonZeroVect}.  The non-zero eigenvectors are therefore
$6(C_{\bar\lambda}^{(0)}+C_{\bar\lambda}^{(1)})\in V_0$ and
$6(C_{\bar\lambda}^{(0)}-C_{\bar\lambda}^{(1)})\in V_6$.
Table~\ref{Tab:Vks} collects the eigenvectors for the other values of
$d(\bar\lambda)$; the eigenspaces $V_k$ with $k\notin\{0,2,4,6,8,10\}$ are empty.

\begin{table}[H]
{\renewcommand{\arraystretch}{1.7}
\begin{tabular}{|l|l|l|l|l|}
\hline
$V_k\;\big/\;d(\bar\lambda)$ & 1 & 2 & 3 & 6 \\ \hline
$V_0$ & $12 C_{\bar\lambda}^{(0)}$ &
        $6(C_{\bar\lambda}^{(0)}+C_{\bar\lambda}^{(1)})$ &
        $4\sum_{i=0}^{2}C_{\bar\lambda}^{(i)}$ &
        $2\sum_{i=0}^{5}C_{\bar\lambda}^{(i)}$ \\ \hline
$V_2$ &  &  &  & $2\sum_{i=0}^{5}\xi^{-i}C_{\bar\lambda}^{(i)}$ \\ \hline
$V_4$ &  &  & $4\sum_{i=0}^{2}\xi^{-2i}C_{\bar\lambda}^{(i)}$
                                          & $2\sum_{i=0}^{5}\xi^{-2i}C_{\bar\lambda}^{(i)}$ \\ \hline
$V_6$ &  & $6(C_{\bar\lambda}^{(0)}-C_{\bar\lambda}^{(1)})$ &  & $2\sum_{i=0}^{5}\xi^{-3i}C_{\bar\lambda}^{(i)}$ \\ \hline
$V_8$ &  &  & $4\sum_{i=0}^{2}\xi^{-4i}C_{\bar\lambda}^{(i)}$
                                          & $2\sum_{i=0}^{5}\xi^{-4i}C_{\bar\lambda}^{(i)}$ \\ \hline
$V_{10}$ &  &  &  & $2\sum_{i=0}^{5}\xi^{-5i}C_{\bar\lambda}^{(i)}$ \\ \hline
\end{tabular}
}
\caption{Eigenvectors of $\mathcal A$ in $G(24,12,18)$.  All other $V_k$ are empty.}\label{Tab:Vks}
\end{table}

\paragraph{Smaller wreath-product groups.}
The eigenspaces $V_k$ admit a uniform description as subspaces of the centres of the group
algebras of smaller wreath products.  We use the convention that, for $\bar\lambda$ with
$\mathfrak p_k\mid d(\bar\lambda)$, the coloured partition $\bar\lambda/\mathfrak p_k$
is defined by dividing every $\beta$-type and every cycle length by $\mathfrak p_k$;
it encodes a conjugacy class in $G(m/\mathfrak p_k,1,n/\mathfrak p_k)$.

\begin{proposition}\label{Prop:Phi}
    For every $k\in\{0,1,\dots,p-1\}$ with $\dim V_k>0$, the map
    \begin{equation}\label{Eq:DefPhi}
        \begin{aligned}
            \varphi_k\colon\; V_k &\longrightarrow Z\!\left[G\bigl(\tfrac{m}{\mathfrak p_k},1,\tfrac{n}{\mathfrak p_k}\bigr)\right]\\
            C_{\bar\lambda}\langle\xi^{-k}\rangle_p &\longmapsto C_{\bar\lambda/\mathfrak p_k}
        \end{aligned}
    \end{equation}
    is an injection of vector spaces, with image
    \begin{equation}\label{Eq:ImPhi}
        \mathrm{Im}\,\varphi_k \;=\; \operatorname{Span}\Bigl\{
            C_{\bar\mu}\,\Big|\,\bar\mu\text{ coloured partition of }\tfrac{n}{\mathfrak p_k}
            \text{ with }\gcd(p,k)\mid\mathfrak B(\bar\mu)\Bigr\}.
        \end{equation}
\end{proposition}
\begin{proof}
    By Lemma~\ref{Lem:NonZeroVect} and Proposition~\ref{Prop:EigenBase}, the
    coloured partitions $\bar\lambda$ contributing to $V_k$ are exactly those with
    all $\beta$-types and all cycle lengths divisible by $\mathfrak p_k$, so the
    operation $\bar\lambda\mapsto\bar\lambda/\mathfrak p_k$ is well defined and
    injective.  Its image consists of those coloured partitions $\bar\mu$ of
    $n/\mathfrak p_k$ for which there exists $\bar\lambda$ in $G(m,p,n)$ with
    $\bar\lambda/\mathfrak p_k=\bar\mu$, i.e.\ such that the multiplied colour-sum
    $\mathfrak p_k\,\mathfrak B(\bar\mu)$ vanishes modulo $p$.  This is exactly the
    condition $\gcd(p,k)\mid\mathfrak B(\bar\mu)$.
\end{proof}

\noindent
We will use $\varphi_k$ to compare the action of $T_j$ on $V_k$ with the cut-and-join on
the smaller wreath-product group.  The comparison hinges on understanding how a single
reflection acts on the labelling $a(\sigma)$ of split classes, which we work out in the
next subsection.

\subsection{Action of a single reflection on split class sums}\label{Subsec:ReflSplit}

We now determine how multiplication by a reflection changes the labelling
$a(\sigma)=\sum_i b(a_i)\bmod d(\sigma)$ of split classes. This gives the action of $T_0$ on
split class sums, which is the key step in the proof of Theorem~\ref{Th:CJTh1}.

\begin{proposition}\label{Prop:RefShift}
    Let $\sigma\in G(m,p,n)$ and let $r_{ij}^{(s)}$ be a reflection of the $\mathcal R$-type.
    Then
    \begin{equation}\label{Eq:RefShift}
        a\!\left(r_{ij}^{(s)}\sigma\right)\;\equiv\;a(\sigma)
        \pmod{\gcd\bigl(d(\sigma),d(r_{ij}^{(s)}\sigma)\bigr)}.
    \end{equation}
\end{proposition}
\begin{proof}
    Multiplication of $\sigma$ by a single reflection $r_{ij}^{(s)}$ produces either a
    \emph{join} of two cycles of $\sigma$ or a \emph{cut} of one cycle.  We treat the
    two cases separately.

    \emph{Join.}  Write the relevant fragment of $\sigma$ as
    \[
        \sigma = \dots(a_1\,\dots\,a_k)_\alpha\,(b_1\,\dots\,b_\ell)_\iota\dots,
    \]
    a $\beta_\alpha$-cycle of length $k$ and a $\beta_\iota$-cycle of length $\ell$.
    A direct check shows that the product $r_{a_i b_j}^{(s)}\sigma$ replaces these two
    cycles by a single $\beta_{\alpha+\iota}$-cycle of length $k+\ell$:
    \[
        \dots(a_1\,\dots\,a_{i-1}\,\tau^s(b_j)\,\tau^s(b_{j+1})\,\dots\,\tau^s(b_\ell)\,
            \tau^{s+\iota}(b_1)\,\dots\,\tau^{s+\iota}(b_{j-1})\,
            \tau^{\iota}(a_i)\,\dots\,\tau^\iota(a_k))_{\alpha+\iota}\dots
    \]
    By the definition of $a$ as a sum of barities,
    \[
        a\!\left(r_{a_i b_j}^{(s)}\sigma\right) - a(\sigma)
        \;=\; s\cdot\ell + \iota(k+j-i).
    \]
    Since $d(\sigma)$ divides every $\beta$-type and every cycle length of $\sigma$, it
    divides $\iota$ and $\ell$, hence the difference $s\ell+\iota(k+j-i)$. On the other
    hand, the $\beta$-type $\alpha+\iota$ and the length $k+\ell$ of the new cycle are sums
    of $\beta$-types and lengths of $\sigma$, so $d(\sigma)\mid d(r_{ij}^{(s)}\sigma)$ and
    $\gcd\bigl(d(\sigma),d(r_{ij}^{(s)}\sigma)\bigr)=d(\sigma)$. This proves the congruence
    in the join case.

    \emph{Cut.}  In the cut case the multiplication is the inverse of a join: writing
    $\sigma'=r_{ij}^{(s)}\sigma$, the join argument applied to $\sigma'$ and the same
    reflection shows that $a(\sigma)-a(\sigma')$ is a multiple of $d(\sigma')$, and the
    role of the two $d$'s is interchanged.  This gives the congruence modulo
    $\gcd(d(\sigma),d(\sigma'))$.
\end{proof}

Combining the cut-and-join description of $T_0$ on $Z[G(m,1,n)]$ with Proposition~\ref{Prop:RefShift}, we obtain the action of $T_0$ on the split class sums in $Z[G(m,p,n)]$.

\begin{corollary}\label{Lem:T0OnSplit}
    Let $\bar\lambda$ be a coloured partition with $C_{\bar\lambda}\subset G(m,p,n)$, and
    suppose that in $Z[G(m,1,n)]$
    \[
        T_0\,C_{\bar\lambda} \;=\; \sum_{\bar\mu} t_{\bar\mu}\,C_{\bar\mu},
    \]
    where each $t_{\bar\mu}$ is a non-negative integer and $\bar\mu$ runs over the
    coloured partitions obtained from $\bar\lambda$ by either a cut or a join of cycles.
    Then in $Z[G(m,p,n)]$, for every $i\in\{0,\dots,d(\bar\lambda)-1\}$,
    \begin{equation}\label{Eq:T0Cut}
        T_0\,C_{\bar\lambda}^{(i)} \;=\;
            \!\!\sum_{\bar\mu\,\text{cut}}\!\!
            t_{\bar\mu}\,C_{\bar\mu}^{(i\,\bmod\,d(\bar\mu))}
        \;+\;
            \!\!\sum_{\bar\mu\,\text{join}}\!\!
            t_{\bar\mu}\,\frac{d(\bar\lambda)}{d(\bar\mu)}\!\!
            \sum_{\substack{j\,\in\,\mathbb Z/d(\bar\mu)\\ j\,\equiv\, i\,(\bmod\,d(\bar\lambda))}}\!\!
                C_{\bar\mu}^{(j)},
    \end{equation}
    where the cut/join sums separate the partitions $\bar\mu$ obtained from $\bar\lambda$
    by a cut from those obtained by a join.
\end{corollary}
\begin{proof}
    Use the unnormalized writing $\mathcal T_0=\sum_{r\in\mathcal R}r$, normalized class sums
    $C_{\bar\lambda}^{(i)}=\frac1{|C_{\bar\lambda}^{(i)}|}\sum_{\sigma\in C_{\bar\lambda}^{(i)}}\sigma$,
    and the size identity $|C_{\bar\lambda}^{(i)}|=|C_{\bar\lambda}|/d(\bar\lambda)$ that follows from
    the transitive free $\mathbb Z/d(\bar\lambda)$-action of $\mathcal A$ on the split parts of
    $C_{\bar\lambda}$.

    In $Z[G(m,1,n)]$ the coefficient $t_{\bar\mu}$ is computed from the unnormalized count
    \[
        N(\bar\lambda\to\bar\mu) \;=\; \#\{(\sigma,r)\,:\,\sigma\in C_{\bar\lambda},\,r\in\mathcal R,\,r\sigma\in C_{\bar\mu}\}
    \]
    as $t_{\bar\mu}=N(\bar\lambda\to\bar\mu)/|C_{\bar\lambda}|$.  For the split version we
    need the per-target count $c_\tau:=\#\{(\sigma,r)\,:\,\sigma\in C_{\bar\lambda}^{(i)},\,r\in\mathcal R,\,r\sigma=\tau\}$
    for $\tau\in C_{\bar\mu}^{(j)}$.  By $\mathcal A$-equivariance, $c_\tau$ depends only on the
    class indices $(i,j)$.

    \emph{Cut case ($d(\bar\mu)\mid d(\bar\lambda)$).}  Proposition~\ref{Prop:RefShift} forces
    $j=i\bmod d(\bar\mu)$.  Summing $c_\tau$ over the $|C_{\bar\mu}^{(j)}|=|C_{\bar\mu}|/d(\bar\mu)$
    targets $\tau$ in that single split class and over the $i$'s, the total recovers
    $N(\bar\lambda\to\bar\mu)$, giving $c_\tau=N(\bar\lambda\to\bar\mu)\,d(\bar\mu)/(d(\bar\lambda)|C_{\bar\mu}|)$.
    Then $T_0\,C_{\bar\lambda}^{(i)}$ acquires the term
    \[
        \frac1{|C_{\bar\lambda}^{(i)}|}\,c_\tau\,|C_{\bar\mu}^{(j)}|\,C_{\bar\mu}^{(j)}
        \;=\;\frac{d(\bar\lambda)}{|C_{\bar\lambda}|}\cdot\frac{N(\bar\lambda\to\bar\mu)\,d(\bar\mu)}{d(\bar\lambda)|C_{\bar\mu}|}\cdot\frac{|C_{\bar\mu}|}{d(\bar\mu)}\,C_{\bar\mu}^{(j)}
        \;=\;t_{\bar\mu}\,C_{\bar\mu}^{(j)},
    \]
    no $d$-factor.

    \emph{Join case ($d(\bar\lambda)\mid d(\bar\mu)$).}  Proposition~\ref{Prop:RefShift} only
    forces $j\equiv i\pmod{d(\bar\lambda)}$, leaving $d(\bar\mu)/d(\bar\lambda)$ admissible
    classes.  The same accounting, now distributing the total over those classes, gives
    $c_\tau=N(\bar\lambda\to\bar\mu)/|C_{\bar\mu}|$ and hence
    \[
        \frac1{|C_{\bar\lambda}^{(i)}|}\sum_{j\,\equiv\, i}c_\tau\,|C_{\bar\mu}^{(j)}|\,C_{\bar\mu}^{(j)}
        \;=\;t_{\bar\mu}\,\frac{d(\bar\lambda)}{d(\bar\mu)}\!\!\sum_{j\,\equiv\, i\,(\bmod\,d(\bar\lambda))}\!\!C_{\bar\mu}^{(j)}.
    \]
\end{proof}

\begin{lemma}\label{Lem:TkOnSplit}
    Let $1\le j\le w-1$, let $\bar\lambda$ be a coloured partition with
    $C_{\bar\lambda}\subset G(m,p,n)$, and write $T_j\,C_{\bar\lambda}=\sum_{\bar\mu}t_{\bar\mu}\,C_{\bar\mu}$
    in $Z[G(m,1,n)]$. Then $d(\bar\mu)=d(\bar\lambda)$ for every $\bar\mu$ that occurs, and for
    every $i\in\{0,\dots,d(\bar\lambda)-1\}$,
    \begin{equation}\label{Eq:TkSplit}
        T_j\,C^{(i)}_{\bar\lambda}\;=\;\sum_{\bar\mu}t_{\bar\mu}\,C^{(i)}_{\bar\mu}.
    \end{equation}
\end{lemma}
\begin{proof}
    Multiplication by $\ell^{pj}_s$ adds $pj$ to the $\beta$-type of the cycle of $\sigma$
    meeting the $\tau$-orbit of $s$, and leaves all cycle lengths unchanged. Since $p$ enters
    the gcd~\eqref{Eq:Defd}, $d(\ell^{pj}_s\sigma)=d(\sigma)$. If this cycle is
    $(a_1\,\dots\,a_l)_\alpha$, with $s$ in the $\tau$-orbit of $a_r$, then
    $\ell^{pj}_s\sigma$ contains the cycle
    $(a_1\,\dots\,a_{r-1}\,\tau^{pj}(a_r)\,\dots\,\tau^{pj}(a_l))_{\alpha+pj}$, and its other
    cycles are those of $\sigma$. Hence
    $a(\ell^{pj}_s\sigma)-a(\sigma)=pj(l-r+1)\equiv0\pmod{d(\sigma)}$, since $d(\sigma)\mid p$.
    Thus every product $\ell^{pj}_s\sigma$ with $\sigma\in C^{(i)}_{\bar\lambda}$ lies in
    $C^{(i)}_{\bar\mu}$ for the corresponding $\bar\mu$, so each $\tau\in C_{\bar\mu}$ is reached
    only from the split class of $\bar\lambda$ with the same index. The counting in the proof
    of Corollary~\ref{Lem:T0OnSplit}, with $|C^{(i)}_{\bar\lambda}|=|C_{\bar\lambda}|/d(\bar\lambda)$
    and $|C^{(i)}_{\bar\mu}|=|C_{\bar\mu}|/d(\bar\lambda)$, gives the coefficient $t_{\bar\mu}$.
\end{proof}

\subsection{The cut-and-join for \texorpdfstring{$G(m,p,n)$}{G(m,p,n)}}
\label{Subsec:CJMain}

The main result of this section is that the cut-and-join operators $T_j$ on $Z[G(m,p,n)]$ correspond, eigenspace by eigenspace, to the projected cut-and-join operators $\pi_{\mathfrak p_k}(T_j)$ on the smaller wreath-product groups $G(m/\mathfrak p_k,1,n/\mathfrak p_k)$ under the embeddings $\varphi_k\colon V_k\hookrightarrow Z[G(m/\mathfrak p_k,1,n/\mathfrak p_k)]$ of Proposition~\ref{Prop:Phi}; see Theorem~\ref{Th:CJTh1} below.

Let $\mathcal{CP}$ denote the set of coloured partitions, and for an integer $\kappa\ge 1$
define $\pi_\kappa\colon\mathcal{CP}\to\mathcal{CP}\cup\{0\}$ by
\begin{equation}\label{Eq:PiOnCP}
    \pi_\kappa(\bar\lambda)=\begin{cases}\bar\lambda/\kappa & \text{if every $\beta$-type and length of }\bar\lambda\text{ is divisible by }\kappa,\\ 0 & \text{otherwise.}\end{cases}
\end{equation}
Extending linearly on class sums yields, for any $m'$ and $n'$ with $\kappa\mid m'$ and $\kappa\mid n'$, a map
\[
    \pi_\kappa\colon Z\!\left[G(m',1,n')\right]\,\longrightarrow\, Z\!\left[G(\tfrac{m'}{\kappa},1,\tfrac{n'}{\kappa})\right],\qquad
    C_{\bar\lambda}\mapsto C_{\bar\lambda/\kappa}\text{ (or }0\text{).}
\]
The map $\pi_\kappa$ is surjective, but it has a large kernel and one has to be careful
about how operators are transported through it.  Write
\begin{equation}\label{Eq:DefSkappa}
    S_\kappa \;:=\; \mathrm{span}\bigl\{\,C_{\bar\lambda}\;:\;\kappa\mid\bar\lambda\,\bigr\}
    \;\subset\; Z[G(m',1,n')]
\end{equation}
for the span of the class sums indexed by those coloured partitions all of whose
$\beta$-types and lengths are divisible by $\kappa$, so that
$Z[G(m',1,n')]=S_\kappa\oplus\ker\pi_\kappa$.  By \eqref{Eq:PiOnCP} the restriction
$\pi_\kappa|_{S_\kappa}$ sends the basis $\{C_{\bar\lambda}:\kappa\mid\bar\lambda\}$
bijectively onto the class-sum basis of $Z[G(\tfrac{m'}{\kappa},1,\tfrac{n'}{\kappa})]$ and is
therefore a linear isomorphism; we denote by
\[
    s_\kappa \;:=\;\bigl(\pi_\kappa|_{S_\kappa}\bigr)^{-1}\colon
    Z\!\left[G(\tfrac{m'}{\kappa},1,\tfrac{n'}{\kappa})\right]\,\longrightarrow\,S_\kappa,
    \qquad C_{\bar\mu}\longmapsto C_{\kappa\bar\mu},
\]
the resulting canonical section of $\pi_\kappa$.

\begin{definition}\label{Def:ProjT}
    The \emph{projected cut-and-join} is the operator
    \begin{equation}\label{Eq:ProjCJZDef}
        \pi_\kappa(T_j)\;:=\;\pi_\kappa\circ T_j\circ s_\kappa\;\colon\;
        Z\!\left[G(\tfrac{m'}{\kappa},1,\tfrac{n'}{\kappa})\right]\longrightarrow
        Z\!\left[G(\tfrac{m'}{\kappa},1,\tfrac{n'}{\kappa})\right].
    \end{equation}
    Equivalently, on the class-sum basis: if $\kappa\mid\bar\lambda$ and
    $T_j\,C_{\bar\lambda}=\sum_{\bar\nu}t_{\bar\nu}\,C_{\bar\nu}$ in $Z[G(m',1,n')]$, then
    \begin{equation}\label{Eq:ProjCJZBasis}
        \pi_\kappa(T_j)\,C_{\bar\lambda/\kappa}\;=\;\!\!\sum_{\bar\nu\,:\,\kappa\mid\bar\nu}\!\!t_{\bar\nu}\,C_{\bar\nu/\kappa};
    \end{equation}
    one transports the structure constants of $T_j$ and discards the targets that are not
    divisible by $\kappa$.  Equivalently, the diagram
    \begin{equation}\label{Eq:ProjCJZDiag}
        \begin{tikzcd}[row sep=1.6em,column sep=2.4em]
            S_\kappa \arrow[r,"T_j"] \arrow[d,"\pi_\kappa"'] & Z[G(m',1,n')] \arrow[d,"\pi_\kappa"]\\
            Z[G(\tfrac{m'}{\kappa},1,\tfrac{n'}{\kappa})] \arrow[r,"\pi_\kappa(T_j)"'] & Z[G(\tfrac{m'}{\kappa},1,\tfrac{n'}{\kappa})]
        \end{tikzcd}
    \end{equation}
    commutes, the left vertical arrow being an isomorphism.
\end{definition}

\begin{remark}\label{Rk:NoDescent}
    Restricting the source of \eqref{Eq:ProjCJZDiag} to $S_\kappa$ is essential, and
    $\pi_\kappa(T_j)$ cannot be obtained by descent through the quotient: the operator
    $T_j$ does \emph{not} preserve $\ker\pi_\kappa$.  For instance, let $m'=n'=2$ and
    $\kappa=2$.  The coloured partition $\bar\lambda=\bigl((1,1)\mid\emptyset\bigr)$ has
    cycle lengths $1,1$, not divisible by $2$, so $C_{\bar\lambda}\in\ker\pi_2$; but both
    reflections $r_{12}^{(0)},r_{12}^{(1)}$ of $G(2,1,2)$ have $\beta$-type $0$ and length
    $2$, so $T_0\,C_{\bar\lambda}$ is a positive multiple of $C_{((2)\mid\emptyset)}$,
    whose image $\pi_2\bigl(C_{((2)\mid\emptyset)}\bigr)=C_{((1)\mid\emptyset)}$ is
    non-zero.  Such a $\bar\lambda$ never occurs as an argument below: in
    Theorem~\ref{Th:CJTh1} the operator $\pi_{\mathfrak p_k}(T_j)$ is only ever evaluated
    on $\varphi_k(V_k)$, and by Lemma~\ref{Lem:NonZeroVect} a basis vector
    $C_{\bar\lambda}\langle\xi^{-k}\rangle_p$ of $V_k$ is non-zero only when
    $\mathfrak p_k\mid d(\bar\lambda)$, hence only when $\mathfrak p_k\mid\bar\lambda$,
    i.e.\ only when $C_{\bar\lambda}\in S_{\mathfrak p_k}$.  (In the example
    $d(\bar\lambda)=\gcd(0,0,1,1,p)=1$, so $C_{\bar\lambda}$ contributes only to $V_0$,
    where $\mathfrak p_0=1$ and $\pi_1=\mathrm{id}$.)
\end{remark}

\begin{theorem}\label{Th:CJTh1}
    Let $j\in\{0,1,\dots,w-1\}$ and $k\in\{0,1,\dots,p-1\}$ with $\dim V_k>0$.
    \begin{enumerate}
        \item\label{Item:Commut}
            $\mathcal A\,\circ\,T_j = T_j\,\circ\,\mathcal A$ on $Z[G(m,p,n)]$, so
            each eigenspace $V_k$ is $T_j$-invariant.
        \item\label{Item:Diag}
            With $\pi_{\mathfrak p_k}\colon Z[G(m,1,n)]\to Z[G(\tfrac m{\mathfrak p_k},1,\tfrac n{\mathfrak p_k})]$
            as in \eqref{Eq:PiOnCP}, the following diagram commutes:
            \begin{equation}\label{Eq:DiagMain}
                \begin{tikzcd}[row sep=2.0em,column sep=2.6em]
                    V_k \arrow[r,"T_j"] \arrow[d,hook,"\varphi_k"'] & V_k \arrow[d,hook,"\varphi_k"]\\
                    Z[G(\tfrac{m}{\mathfrak p_k},1,\tfrac{n}{\mathfrak p_k})] \arrow[r,"\pi_{\mathfrak p_k}(T_{pj})"'] & Z[G(\tfrac{m}{\mathfrak p_k},1,\tfrac{n}{\mathfrak p_k})].
                \end{tikzcd}
            \end{equation}
            Here $T_j$ on the top row is the $G(m,p,n)$-operator of \eqref{Eq:DefTGmpn}, and
            $T_{pj}$ on the bottom row is the $G(m,1,n)$-operator of
            Subsection~\ref{Subsec:CJGm1n}, of which $T_j$ is the restriction.
    \end{enumerate}
\end{theorem}

\begin{proof}
    Assertion \ref{Item:Commut} is the content of \eqref{Eq:ATCommute}.

    For assertion \ref{Item:Diag}, fix a basis vector
    $v = C_{\bar\lambda}\langle\xi^{-k}\rangle_p\in V_k$ (so $\mathfrak p_k\mid d(\bar\lambda)$),
    write $T_0\,C_{\bar\lambda} = \sum_{\bar\mu} t_{\bar\mu}\,C_{\bar\mu}$ in $Z[G(m,1,n)]$,
    and treat $j=0$. The cases $j\ne0$ are simpler: by Lemma~\ref{Lem:TkOnSplit},
    $T_j(v)=\sum_{\bar\mu}t_{\bar\mu}\,C_{\bar\mu}\langle\xi^{-k}\rangle_p$ directly, with
    $\mathfrak p_k\mid d(\bar\mu)=d(\bar\lambda)$, and the rest of the argument is unchanged.

    \emph{Top-then-right.}  Using \eqref{Eq:DefEigenvect} and Lemma~\ref{Lem:T0OnSplit},
    \[
        T_0(v) \;=\; \sum_{i=0}^{p-1}\xi^{-ik}\,T_0\,C_{\bar\lambda}^{(i)}
        \;=\; \sum_{i=0}^{p-1}\xi^{-ik}\!\Biggl[
            \!\sum_{\bar\mu\text{ cut}}\!t_{\bar\mu}\,C_{\bar\mu}^{(i\bmod d(\bar\mu))}
            \,+\!\sum_{\bar\mu\text{ join}}\!t_{\bar\mu}\,\tfrac{d(\bar\lambda)}{d(\bar\mu)}\!\!\sum_{j\equiv i\,(d(\bar\lambda))}\!\!C_{\bar\mu}^{(j)}\Biggr].
    \]
    For each $\bar\mu$, regroup the outer sum over $i$ by the residue $j$ of
    $C_{\bar\mu}^{(j)}$.

    \emph{Cut $\bar\mu$, $j\in\mathbb Z/d(\bar\mu)\mathbb Z$.}  The contribution is
    $t_{\bar\mu}\bigl[\sum_{i\,:\,i\equiv j\,(d(\bar\mu))}\xi^{-ik}\bigr]\,C_{\bar\mu}^{(j)}$.
    The bracketed sum is geometric in $\xi^{-d(\bar\mu)k}$ with $p/d(\bar\mu)$ terms;
    it equals $(p/d(\bar\mu))\,\xi^{-jk}$ when $\mathfrak p_k\mid d(\bar\mu)$ and vanishes
    otherwise.  Summing $j$, the cut contribution becomes
    \[
        \sum_{\substack{\bar\mu\text{ cut}\\ \mathfrak p_k\mid d(\bar\mu)}}\!
            t_{\bar\mu}\,\frac{p}{d(\bar\mu)}\sum_{j\in\mathbb Z/d(\bar\mu)}\xi^{-jk}\,C_{\bar\mu}^{(j)}
        \;=\;\sum_{\substack{\bar\mu\text{ cut}\\ \mathfrak p_k\mid d(\bar\mu)}}\!
            t_{\bar\mu}\,C_{\bar\mu}\langle\xi^{-k}\rangle_p,
    \]
    using the identity $C_{\bar\mu}\langle\xi^{-k}\rangle_p = (p/d(\bar\mu))\sum_{j\in\mathbb Z/d(\bar\mu)}\xi^{-jk}C_{\bar\mu}^{(j)}$
    valid when $\mathfrak p_k\mid d(\bar\mu)$ (a direct unfolding of \eqref{Eq:DefEigenvect}).

    \emph{Join $\bar\mu$, $j\in\mathbb Z/d(\bar\mu)\mathbb Z$.}  Here $\mathfrak p_k\mid d(\bar\lambda)\mid d(\bar\mu)$
    automatically, so $\xi^{-d(\bar\lambda)k}=1$ and the inner constraint
    $j\equiv i\pmod{d(\bar\lambda)}$ collapses the geometric sum to
    $(p/d(\bar\lambda))\,\xi^{-jk}$.  Multiplying by $t_{\bar\mu}\,d(\bar\lambda)/d(\bar\mu)$
    and re-collecting,
    \[
        \sum_{\bar\mu\text{ join}}t_{\bar\mu}\,\frac{p}{d(\bar\mu)}\sum_{j\in\mathbb Z/d(\bar\mu)}\xi^{-jk}\,C_{\bar\mu}^{(j)}
        \;=\;\sum_{\bar\mu\text{ join}}t_{\bar\mu}\,C_{\bar\mu}\langle\xi^{-k}\rangle_p.
    \]

    Combining cut-and-join contributions,
    \begin{equation}\label{Eq:LHSPath}
        T_0(v) \;=\;\!\!\sum_{\substack{\bar\mu\\ \mathfrak p_k\mid d(\bar\mu)}}\!\!t_{\bar\mu}\,C_{\bar\mu}\langle\xi^{-k}\rangle_p,
    \end{equation}
    where the condition $\mathfrak p_k\mid d(\bar\mu)$ is equivalent to
    $\mathfrak p_k\mid\bar\mu$ (i.e.\ to every $\beta$-type and length of $\bar\mu$ being
    divisible by $\mathfrak p_k$), since $d(\bar\mu)=\gcd$ of those quantities and $p$.

    Apply $\varphi_k$:
    \begin{equation}\label{Eq:TopPath}
        \varphi_k(T_0(v)) \;=\;\!\!\sum_{\substack{\bar\mu\\ \mathfrak p_k\mid \bar\mu}}\!\!t_{\bar\mu}\,C_{\bar\mu/\mathfrak p_k}
        \;=\;\pi_{\mathfrak p_k}\!\Bigl(\sum_{\bar\mu}t_{\bar\mu}\,C_{\bar\mu}\Bigr)
        \;=\;\pi_{\mathfrak p_k}\bigl(T_0\,C_{\bar\lambda}\bigr).
    \end{equation}

    \emph{Bottom-then-right.}  Since $v\neq 0$ we have $\mathfrak p_k\mid d(\bar\lambda)$
    and hence $\mathfrak p_k\mid\bar\lambda$, so $C_{\bar\lambda}\in S_{\mathfrak p_k}$ and
    $s_{\mathfrak p_k}\bigl(C_{\bar\lambda/\mathfrak p_k}\bigr)=C_{\bar\lambda}$.  Therefore
    \eqref{Eq:ProjCJZDef} applies and gives
    \begin{equation}\label{Eq:RHSPath}
        \pi_{\mathfrak p_k}(T_0)\bigl(\varphi_k(v)\bigr)
        \;=\;\pi_{\mathfrak p_k}(T_0)\bigl(C_{\bar\lambda/\mathfrak p_k}\bigr)
        \;=\;\pi_{\mathfrak p_k}\Bigl(T_0\,s_{\mathfrak p_k}\bigl(C_{\bar\lambda/\mathfrak p_k}\bigr)\Bigr)
        \;=\;\pi_{\mathfrak p_k}\bigl(T_0\,C_{\bar\lambda}\bigr),
    \end{equation}
    which agrees with \eqref{Eq:TopPath}.  Diagram~\eqref{Eq:DiagMain} therefore commutes
    on the basis vectors $C_{\bar\lambda}\langle\xi^{-k}\rangle_p$, hence on all of $V_k$.
\end{proof}

%\noindent
%Theorem~\ref{Th:CJTh1} reduces the analysis of the cut-and-join operators on
%$Z[G(m,p,n)]$ to the projected operators $\pi_{\mathfrak p_k}(T_j)$ on smaller
%wreath-product centers.  The next subsection makes the latter completely explicit on
%the polynomial side, where the projection becomes a rescaling
%$\tilde{\mathbf q}=\mathbf q/\mathfrak p_k$ with an overall factor $\mathfrak p_k^{2}$
%for the second-order operator and $\mathfrak p_k$ for the first-order ones.

\subsection{The projected cut-and-join}\label{Subsec:CJPoly}

Theorem~\ref{Th:CJTh1} reduces the study of the operators $T_j$ on $Z[G(m,p,n)]$ to that
of the projected operators $\pi_{\mathfrak p_k}(T_j)$ on the centres of the smaller
wreath-product groups.  We now make the latter explicit on the polynomial side,
where they become the cut-and-join operators of the smaller group up to an explicit
constant and a rescaling of the variables, and we assemble them into the operators
$\mathfrak{CJ}_0,\dots,\mathfrak{CJ}_{w-1}$ that will act on the generating function of the
next section.

Throughout this subsection $\kappa$, $m'$ and $n'$ are positive integers.  The
class-sum projection $\pi_\kappa\colon Z[G(m'\kappa,1,n'\kappa)]\to Z[G(m',1,n')]$ of
\eqref{Eq:PiOnCP} transports to the polynomial side through the isomorphism $\Theta$ of
\eqref{Eq:DefIsoB}: define
$\pi_\kappa\colon\Complex[\mathbf q]_{n'\kappa}\to\Complex[\mathbf q]_{n'}$ on the
generators by
\begin{equation}\label{Eq:PiOnQ}
    \pi_\kappa\bigl(q_i^{(\alpha)}\bigr) \;=\; \begin{cases}q_{i/\kappa}^{(\alpha/\kappa)} & \text{if }\kappa\mid i\text{ and }\kappa\mid\alpha,\\ 0 & \text{otherwise,}\end{cases}
\end{equation}
and extend as an algebra homomorphism.  This matches \eqref{Eq:PiOnCP}: the monomial
$\Theta(C_{\bar\lambda})=q_{\lambda_0}^{(0)}\cdots q_{\lambda_{m-1}}^{(m-1)}$ has non-zero
image precisely when every $\beta$-type and every cycle length of $\bar\lambda$ is
divisible by $\kappa$, and in that case its image is $\Theta(C_{\bar\lambda/\kappa})$.

\begin{definition}\label{Def:ProjCJ}
    Let $s_\kappa\colon\Complex[\mathbf q]_{n'}\to\Complex[\mathbf q]_{n'\kappa}$ be the
    algebra homomorphism determined by
    $s_\kappa\bigl(q_i^{(\alpha)}\bigr)=q_{\kappa i}^{(\kappa\alpha)}$; it corresponds under
    $\Theta$ to the section $s_\kappa$ of Definition~\ref{Def:ProjT} and satisfies
    $\pi_\kappa\circ s_\kappa=\mathrm{id}$.  The \emph{projected cut-and-join} is
    \begin{equation}\label{Eq:ProjCJDef}
        \pi_\kappa(\mathcal{CJ}_j)\;:=\;\pi_\kappa\circ\mathcal{CJ}_j\circ s_\kappa
        \;\colon\;\Complex[\mathbf q]_{n'}\longrightarrow\Complex[\mathbf q]_{n'},
    \end{equation}
    where the middle $\mathcal{CJ}_j$ is the $G(m'\kappa,1,n'\kappa)$-cut-and-join operator
    \eqref{Eq:CJ_0Recall}--\eqref{Eq:CJ_kRecall}.  Under $\Theta$ it corresponds to the
    class-sum operator $\pi_\kappa(T_j)$ of \eqref{Eq:ProjCJZDef}.
\end{definition}

\begin{proposition}\label{Prop:ProjCJExplicit}
    Let $\kappa,m',n'\ge1$.  Then
    \begin{align}
        \pi_\kappa\bigl(\mathcal{CJ}_0\bigr)
            &\;=\; \kappa^{2}\,\mathcal{CJ}_0(\tilde{\mathbf q}),
            \qquad\text{where }\ \tilde q_i^{(\alpha)}:= q_i^{(\alpha)}/\kappa,
            \label{Eq:ProjCJExplicit}\\
        \pi_\kappa\bigl(\mathcal{CJ}_j\bigr)
            &\;=\;\begin{cases}
                \kappa\,\mathcal{CJ}_{j/\kappa} & \text{if }\kappa\mid j,\\[2pt]
                0 & \text{otherwise,}
            \end{cases}
            \qquad (j\ge1),
            \label{Eq:ProjCJExplicitk}
    \end{align}
    where on the right-hand sides $\mathcal{CJ}_0$ and $\mathcal{CJ}_{j/\kappa}$ denote the
    cut-and-join operators \eqref{Eq:CJ_0Recall}--\eqref{Eq:CJ_kRecall} of the smaller
    group $G(m',1,n')$.
\end{proposition}
\begin{proof}
    Throughout, $m=m'\kappa$ denotes the number of colours of the larger group
    $G(m'\kappa,1,n'\kappa)$.

    Consider first $\mathcal{CJ}_0$.  Precomposing with $s_\kappa$ and postcomposing with
    $\pi_\kappa$ as in \eqref{Eq:ProjCJDef} retains exactly those terms of
    \eqref{Eq:CJ_0Recall} in which all of $i,j,\alpha,\gamma$ are divisible by $\kappa$.
    Writing $i=\kappa i'$, $j=\kappa j'$, $\alpha=\kappa\alpha'$, $\gamma=\kappa\gamma'$,
    the first-order term acquires the coefficient $i+j=\kappa(i'+j')$, while the
    second-order term acquires
    \[
        m\,ij\;=\;(m'\kappa)\,(\kappa i')\,(\kappa j')\;=\;\kappa^{3}\,m'\,i'j' .
    \]
    Hence, after re-indexing, the resulting operator on $\Complex[\mathbf q]_{n'}$ is
    \[
        \frac{1}{2}\!\!\sum_{\substack{i',j'\ge 1\\ \alpha',\gamma'\in\Integer/m'\Integer}}\!\!
            \Bigl(\kappa\,(i'+j')\,q^{(\alpha')}_{i'} q^{(\gamma')}_{j'}\pder{}{q^{(\alpha'+\gamma')}_{i'+j'}}
            + \kappa^{3}\,m'\,i'j'\,q^{(\alpha'+\gamma')}_{i'+j'}\frac{\partial^2}{\partial q^{(\alpha')}_{i'}\partial q^{(\gamma')}_{j'}}\Bigr).
    \]
    Under a rescaling $q=c\,\tilde q$ a term of shape $q\,q\,\partial_q$ is multiplied by
    $c$ and a term of shape $q\,\partial_q\partial_q$ by $c^{-1}$.  The two coefficients
    above therefore become $\kappa c$ and $\kappa^{3}c^{-1}$; these agree exactly when
    $c=\kappa$, and their common value is then $\kappa^{2}$ which leads to
    \eqref{Eq:ProjCJExplicit}.

    Now let $j\ge1$, so that $\mathcal{CJ}_j=\sum_{i,\alpha}i\,q_i^{(\alpha+j)}\,\partial/\partial q^{(\alpha)}_i$
    by \eqref{Eq:CJ_kRecall}.  A term survives the projection only if $\kappa\mid i$,
    $\kappa\mid\alpha$ and $\kappa\mid\alpha+j$; the last two force $\kappa\mid j$, so
    $\pi_\kappa(\mathcal{CJ}_j)=0$ unless $\kappa\mid j$.  If $\kappa\mid j$, writing
    $i=\kappa i'$ and $\alpha=\kappa\alpha'$ leaves the coefficient $i=\kappa i'$ and turns
    the colour shift $j$ into $j/\kappa$, which gives $\kappa\,\mathcal{CJ}_{j/\kappa}$
    and proves \eqref{Eq:ProjCJExplicitk}.
\end{proof}

\begin{remark}\label{Rk:Normalisation}
    Proposition~\ref{Prop:ProjCJExplicit} does not depend on the convention of
    Subsection~\ref{Subsec:CJGm1n}, by which $q^{(i)}_k$ stands for $q^{(i)}_k/m^k$. Indeed,
    every term of $\mathcal{CJ}_0$ and $\mathcal{CJ}_c$ is invariant under the substitution
    $q^{(\alpha)}_k\mapsto c^kq^{(\alpha)}_k$, so changing the convention only multiplies each
    homogeneous component of $\Complex[\mathbf q]$ by a constant. These constants commute with
    the cut-and-join operators, which preserve the degree, and cancel in
    $\pi_\kappa\circ\mathcal{CJ}_j\circ s_\kappa$.
\end{remark}

\subsubsection{The cut-and-join operators \texorpdfstring{$\mathfrak{CJ}_j$}{CJ\_j}}
For the rest of this section let $\Theta_k\colon V_k\xrightarrow{\sim}\mathrm{Im}\,\varphi_k$
be the isomorphism $C_{\bar\lambda}\langle\xi^{-k}\rangle_p\mapsto C_{\bar\lambda/\mathfrak p_k}$
of Proposition~\ref{Prop:Phi} (this is $\varphi_k$ in its image), and let
$\widetilde\Theta\colon\mathrm{Im}\,\varphi_k\xrightarrow{\sim}\Complex[\tilde{\mathbf q}]_{n/\mathfrak p_k}$
be the standard isomorphism $\Theta$ for the smaller wreath-product group, expressed
in the rescaled variables $\tilde q=\mathbf q/\mathfrak p_k$ of
Proposition~\ref{Prop:ProjCJExplicit}.

By \eqref{Eq:DefTGmpn} the operator $T_j$ on $Z[G(m,p,n)]$ is
multiplication by the class sum of the reflections of $\mathcal L^{pj}$-type, i.e.\ of
$\beta$-type $pj$; under the inclusion $Z[G(m,p,n)]\subset\Complex[G(m,1,n)]$ it is the
restriction of the $G(m,1,n)$-operator carrying the colour index $pj$, which corresponds
under $\Theta$ to $\mathcal{CJ}_{pj}$.  Note that
$\mathfrak p_k\mid p\mid pj$, so \eqref{Eq:ProjCJExplicitk} always applies with a non-zero
outcome, and $pj/\mathfrak p_k<m/\mathfrak p_k$ because $j\le w-1$.  We may therefore define
\begin{equation}\label{Eq:DefBigCJ}
    \mathfrak{CJ}_j \;:=\;
    \bigoplus_{\substack{k=0,\dots,p-1\\ \dim V_k>0}}
    (\widetilde\Theta\circ\Theta_k)^{-1}
    \circ\,\pi_{\mathfrak p_k}\bigl(\mathcal{CJ}_{pj}\bigr)\,
    \circ\,(\widetilde\Theta\circ\Theta_k)
\end{equation}
as an operator on $Z[G(m,p,n)]$ (acting diagonally on the eigenspace decomposition
$Z[G(m,p,n)]=\bigoplus_k V_k$); transported to the polynomial side it acts on the
homogeneous component $\Complex[\mathbf q]_n$ of total degree $n$.  By
Proposition~\ref{Prop:ProjCJExplicit} the block of \eqref{Eq:DefBigCJ} indexed by $k$ is
$\mathfrak p_k^{2}\,\mathcal{CJ}_0(\tilde{\mathbf q})$ when $j=0$ and
$\mathfrak p_k\,\mathcal{CJ}_{pj/\mathfrak p_k}$ when $j\ge1$.

For the generating function of the next section only the block $k=0$ will be needed, and
there the statement takes a particularly simple form.  Write
\begin{equation}\label{Eq:DefQp}
    \Complex[\mathbf q]^{(p)}_n \;:=\;
    \mathrm{span}\Bigl\{\,\mathbf q_{\bar\lambda}\;:\;p\ \Big|\ \mathfrak B(\bar\lambda)\,\Bigr\}
    \;\subseteq\;\Complex[\mathbf q]_n
\end{equation}
for the span of the monomials indexed by the coloured partitions whose conjugacy class
lies in $G(m,p,n)$; by Proposition~\ref{Prop:Phi} with $k=0$ this is exactly
$\Theta(\mathrm{Im}\,\varphi_0)$.

\begin{corollary}\label{Cor:CJTransfer}
    The composite $\Theta\circ\varphi_0\colon V_0\to\Complex[\mathbf q]^{(p)}_n$ is an
    isomorphism, and for every $j\in\{0,\dots,w-1\}$ the diagram
    \begin{equation}\label{Eq:CJTransferDiag}
    \begin{tikzcd}[row sep=1.8em,column sep=3.0em]
        V_0 \arrow[r,"T_j"] \arrow[d,"\Theta\circ\varphi_0"'] & V_0 \arrow[d,"\Theta\circ\varphi_0"]\\
        \Complex[\mathbf q]^{(p)}_n \arrow[r,"\mathfrak{CJ}_j"'] & \Complex[\mathbf q]^{(p)}_n
    \end{tikzcd}
    \end{equation}
    commutes, where $T_j$ is the $G(m,p,n)$-multiplication operator of
    \eqref{Eq:DefTGmpn} and $\mathfrak{CJ}_j$ is defined by \eqref{Eq:DefBigCJ}.  On this
    block no rescaling occurs and
    \begin{equation}\label{Eq:CJonV0}
        \mathfrak{CJ}_0\big|_{\Complex[\mathbf q]^{(p)}_n}=\mathcal{CJ}_0,
        \qquad
        \mathfrak{CJ}_j\big|_{\Complex[\mathbf q]^{(p)}_n}=\mathcal{CJ}_{pj}\quad(1\le j\le w-1),
    \end{equation}
    the cut-and-join operators \eqref{Eq:CJ_0Recall}--\eqref{Eq:CJ_kRecall} of $G(m,1,n)$
    themselves.
\end{corollary}
\begin{proof}
    Since $\gcd(p,0)=p$ we have $\mathfrak p_0=1$, so $\varphi_0$ is the identity on
    coloured partitions and Proposition~\ref{Prop:Phi} identifies $V_0$ with
    $\mathrm{span}\{C_{\bar\lambda}:p\mid\mathfrak B(\bar\lambda)\}\subset Z[G(m,1,n)]$;
    composing with $\Theta$ gives the asserted isomorphism onto
    $\Complex[\mathbf q]^{(p)}_n$.  Moreover $\pi_1$ and $s_1$ are the identity, so
    $\pi_{\mathfrak p_0}(\mathcal{CJ}_{pj})=\mathcal{CJ}_{pj}$ and the rescaling
    $\tilde{\mathbf q}=\mathbf q/\mathfrak p_0$ is trivial; the block $k=0$ of
    \eqref{Eq:DefBigCJ} is therefore $\mathcal{CJ}_{pj}$, which is \eqref{Eq:CJonV0}
    (with $\mathcal{CJ}_{p\cdot 0}=\mathcal{CJ}_0$).  Both these operators preserve
    $\Complex[\mathbf q]^{(p)}_n$: $\mathcal{CJ}_0$ preserves the total $\beta$-type of a
    monomial, and $\mathcal{CJ}_{pj}$ shifts it by $pj\equiv0\pmod p$.  The commutativity
    of \eqref{Eq:CJTransferDiag} is now the case $k=0$ of Theorem~\ref{Th:CJTh1},
    transported through $\Theta$.
\end{proof}

\section{Hurwitz numbers, and their properties}\label{Sec:Hurwitz}
\subsection{Generating function and cut-and-join equation}
%The cut-and-join PDE for $\mathcal H$ now follows from Corollary~\ref{Cor:CJTransfer}
%by the same argument as in the $G(m,1,n)$ case of \cite{FGK24}: differentiating the
%generating function in $\beta_j$ counts one extra reflection of the $\mathcal R$- (for
%$j=0$) or $\mathcal L^{pj}$-type (for $j\ge 1$), which on the algebra side is exactly
%multiplication by $\mathcal T_j$.

In this subsection we fix three positive integers $m,n,p$ such
	that $p\mid m$, and we let $w=m/p$. Denote also by $\overline{\lambda}$ an $m$-coloured partition
	of $n$ such that the conjugacy class $C_{\overline{\lambda}}$ of $G(m,1,n)$ is contained in
	$G(m,p,n)$, that is, satisfies \eqref{Eq:G(mpn)}.
	Recall the conjugacy classes $\mathcal{R}$ and $\mathcal{L}^{pj}$, $1\le j\le w-1$, of
	reflections of $G(m,p,n)$ introduced in Section~\ref{Sec:CJGmpn}.

% \begin{definition}\label{Def:HurwNumb}
%     Denote by $M\bydef n_0+n_1+\dots+n_{w-1}$.
%     A sequence of reflections $(\sigma_1 ,\dots, \sigma_{M})$
%     of the group $G(m,p,n)$ is said to have {\em profile} 
%     $(\overline{\lambda},n_0,n_1,\dots,n_{w-1})$ if
%     $\#\{k \mid \sigma_k \in {\mathcal R}\} = n_0$, $\#\{k \mid
%     \sigma_k\in {\mathcal L}^k\} = n_1,\#\{k \mid
%     \sigma_k\in {\mathcal L}^{2k}\} = n_2,\dots,
%     \#\{k \mid\sigma_k\in {\mathcal L}^{w-1}\} = n_{w-1}$ and $\sigma_1 \dots
%     \sigma_{M} \in C_{\overline{\lambda}}$. 
%     The {\em Hurwitz numbers
%         for the group $G(m,p,n)$} are $h_{n_0,n_1,\dots,n_{w-1}\overline{\lambda}}
%     = \frac{1}{|G(m,p,n)|}\#\{(\sigma_1 \dots \sigma_M) \text{ is a sequence of profile
%     } (\overline{\lambda},n_0,n_1,\dots,n_{w-1})\}$.
%     In particular, Hurwitz numbers for for the group $G(m,m,n)$ depend
%     only on the reflections belonging to ${\mathcal R}$.
% \end{definition}

\begin{definition}\label{Def:HurwNumb}
    Let $\mathbf n=(n_0,n_1,\dots,n_{w-1})$ be a sequence of non-negative integers, and
    let $\tilde{\mathbf n}=(\tilde n_0,\dots,\tilde n_{m-1})$ be defined by
    $\tilde n_{pj}=n_j$ for $j=0,\dots,w-1$ and $\tilde n_c=0$ when $p\nmid c$.
    The \emph{Hurwitz numbers for the reflection group $G(m,p,n)$} are
    \[
        h^{G(m,p,n)}_{\mathbf{n},\overline{\lambda}} \bydef h^{G(m,1,n)}_{\tilde{\mathbf{n}},\overline{\lambda}}.
    \]
    In other words, $h^{G(m,p,n)}_{\mathbf{n},\overline{\lambda}}$ is $\frac{1}{m^nn!}$ times
    the number of sequences of reflections of $G(m,p,n)$ consisting of $n_0$ reflections from
    $\mathcal R$ and $n_j$ reflections from $\mathcal L^{pj}$, $j=1,\dots,w-1$, whose product
    lies in $C_{\overline\lambda}$.
\end{definition}
	\begin{remark}
		\label{Rk:EqualSplit}With the notations of the definition above,
		let $C_{\overline{\lambda}}$ split into the conjugacy classes
		$C_{\overline\lambda}^{(0)},\dots,C_{\overline\lambda}^{(d(\overline\lambda)-1)}$ of
		$G(m,p,n)$, and put $M=n_0+\dots+n_{w-1}$.
		Denote by $\mathcal{S}^{(i)}_{{\mathbf{n}},\overline{\lambda}}$ the set of $M$-tuples
		of reflections of $G(m,p,n)$ as in Definition~\ref{Def:HurwNumb} whose product
		$\sigma_1\cdots\sigma_{M}$ belongs to $C^{(i)}_{\overline\lambda}$, and put
    		$h_{\mathbf{n},\overline\lambda}^{(i)} = \frac{1}{|G(m,1,n)|}\#\mathcal{S}^{(i)}_{\mathbf{n},\overline\lambda}$, so that
		$h_{\mathbf{n},\overline\lambda}^{(0)} + \dots + h_{\mathbf{n},\overline\lambda}^{(d(\overline\lambda)-1)} =
		h^{G(m,p,n)}_{\mathbf{n},\overline\lambda}$. Conjugating every factor of a tuple by
		$(L_1^1)^{j-i}$ preserves the types of the reflections and maps the product to
		$\mathcal A^{j-i}(\sigma_1\cdots\sigma_M)$; by Theorem~\ref{Th:ConjClass} and
		Proposition~\ref{Prop:InvA} this is a bijection between
		$\mathcal{S}^{(i)}_{\mathbf{n},\overline\lambda}$ and $\mathcal{S}^{(j)}_{\mathbf{n},\overline\lambda}$ for
		any $i$ and $j$. Hence $h_{\mathbf{n},\overline\lambda}^{(0)}=\dots=h_{\mathbf{n},\overline\lambda}^{(d(\overline\lambda)-1)}$, that is,
		$h_{\mathbf{n},\overline\lambda}^{(i)} = \frac{1}{d(\overline\lambda)}h^{G(m,p,n)}_{\mathbf{n},\overline\lambda}$ for all $i$.
		This shows that it suffices to consider the numbers $h^{G(m,p,n)}_{\mathbf{n},\overline\lambda}$.
	\end{remark}

	The generating function for the Hurwitz numbers of the reflection group $G(m,p,n)$ is

	\begin{equation}\label{Eq:GenFunctG(mpn)}
		\mathcal{H}^{G(m,p,n)}(\beta_0,\beta_1,\dots,\beta_{w-1},\mathbf{q}) =
		\sum_{\mathbf n}\sum_{\overline{\lambda}}
		\frac{ h^{G(m,p,n)}_{\mathbf n,\overline{\lambda}}}{n_0!n_1!\cdots n_{w-1}!}
		\mathbf q_{\overline{\lambda}}\beta_0^{n_0}\beta_1^{n_1}\cdots\beta_{w-1}^{n_{w-1}},
	\end{equation}
	where $\beta_{0}$ and $\beta_{j}$, $1\le j\le w-1$, keep track of the reflections belonging
	to $\mathcal{R}$ and $\mathcal{L}^{pj}$ respectively.
    In the case where $m=p$, the generating function \eqref{Eq:GenFunctG(mpn)} simplifies to

	\begin{equation}\label{Eq:GenFunctG(mmn)}
		\mathcal{H}^{G(m,m,n)}(\beta_0,\mathbf{q}) =
		\sum_{n_0}\sum_{\overline{\lambda}}
		\frac{ h^{G(m,m,n)}_{n_0,\overline{\lambda}}}{n_0!}
		\mathbf q_{\overline{\lambda}}\beta_0^{n_0}.
	\end{equation}

    Recall that in $G(m,m,n)$ only the reflections in $\mathcal{R}$ are taken into account.
    We also put $\mathcal H^{G(m,p,0)}=1$ and consider the total generating function
    \begin{equation}\label{Eq:GenFunctTotal}
        \mathcal H^{G(m,p)}(\beta_0,\dots,\beta_{w-1},\mathbf q)\bydef
        \sum_{n\ge0}\mathcal H^{G(m,p,n)}(\beta_0,\dots,\beta_{w-1},\mathbf q).
    \end{equation}
    Summing over $n$ is legitimate for the cut-and-join operators: although the operators
    $\mathfrak{CJ}_j$ on $Z[G(m,p,n)]$ depend on $n$ through the eigenspaces $V_k$ with
    $k\neq0$, their restrictions to $\Complex[\mathbf q]^{(p)}_n$, which contains
    $\mathcal H^{G(m,p,n)}$, are the operators $\mathcal{CJ}_0$ and $\mathcal{CJ}_{pj}$ of
    Corollary~\ref{Cor:CJTransfer}, which do not depend on $n$.

\begin{theorem}\label{Th:CJEquation}
    The generating function $\mathcal H^{G(m,p,n)}(\beta_0,\dots,\beta_{w-1},\mathbf q)$ satisfies
    \begin{equation}\label{Eq:CJequationG(mpn)}
        \pder{\mathcal H^{G(m,p,n)}}{\beta_j} \;=\; \mathfrak{CJ}_j(\mathcal H^{G(m,p,n)}),
        \qquad j = 0,1,\dots,w-1.
    \end{equation}
    Similarly, the generating function $\mathcal H^{G(m,m,n)}(\beta_0,\mathbf q)$ satisfies 
    \begin{equation}\label{Eq:CJequationG(mmn)}
        \pder{\mathcal H^{G(m,m,n)}}{\beta_0} \;=\; \mathfrak{CJ}_0(\mathcal H^{G(m,m,n)}).
    \end{equation}
\end{theorem}

		\begin{proof}
        The proof follows \textit{mutatis mutandis} the proof of theorem 3.1 from \cite{FGK24}. 
		\end{proof}

\begin{corollary}\label{Cor:exp(p1)Gm}
    \begin{equation}\label{Eq:GenFuncG}
        \mathcal H^{G(m,p)}(\beta_0,\dots,\beta_{w-1},\mathbf q)
        \;=\; \exp\Bigl(\beta_0\,\mathcal{CJ}_0+\sum_{j=1}^{w-1}\beta_j\,\mathcal{CJ}_{pj}\Bigr)\,e^{q_1^{(0)}},
    \end{equation}
    and $\mathcal H^{G(m,p,n)}$ is the homogeneous component of degree $n$ of the right-hand
    side.
\end{corollary}
\begin{proof}
    For each $n$, the initial value $\mathcal H^{G(m,p,n)}|_{\beta_0=\dots=\beta_{w-1}=0}$ counts
    the empty sequence of reflections, whose product is the identity element; it is the
    homogeneous component of degree $n$ of $e^{q_1^{(0)}}$. The operators $T_j$ commute, being
    multiplication operators in the commutative algebra $Z[G(m,p,n)]$; hence so do the
    $\mathfrak{CJ}_j$ by Corollary~\ref{Cor:CJTransfer}, and \eqref{Eq:CJequationG(mpn)}
    integrates to the stated formula for $\mathcal H^{G(m,p,n)}$. Summing over $n$, and using
    $\mathfrak{CJ}_0=\mathcal{CJ}_0$ and $\mathfrak{CJ}_j=\mathcal{CJ}_{pj}$ on
    $\Complex[\mathbf q]^{(p)}_n$, gives \eqref{Eq:GenFuncG}.
\end{proof}
As in~\cite[Theorem~3.7 and Corollary~3.8]{FGK24}, this gives an explicit expansion of the
generating function in Schur functions.
\begin{proposition}\label{Prop:Schur}
    For an $m$-tuple of partitions $\overline\lambda=(\lambda_0,\dots,\lambda_{m-1})$ put
    \[
        c_0(\overline\lambda)\bydef m\sum_{\alpha=0}^{m-1}\sum_{\square\in\lambda_\alpha}c(\square)
        =\frac m2\sum_{\alpha=0}^{m-1}\sum_{i\ge1}\lambda_{\alpha,i}(\lambda_{\alpha,i}-2i+1),
        \qquad
        c_k(\overline\lambda)\bydef\sum_{\alpha=0}^{m-1}\zeta^{k\alpha}|\lambda_\alpha|,
    \]
    where $c(\square)$ denotes the content of a box and $\zeta=e^{2\pi i/m}$. Then, in the
    variables $u^{(\alpha)}_i$ of Proposition~\ref{Pp:ChangeVar},
    \[
        \mathcal H^{G(m,p,n)}(\beta_0,\dots,\beta_{w-1},\mathbf q)
        =\sum_{\overline\lambda}
        \exp\Bigl(\beta_0\,c_0(\overline\lambda)+\sum_{j=1}^{w-1}\beta_j\,c_{pj}(\overline\lambda)\Bigr)
        \prod_{\alpha=0}^{m-1}s_{\lambda_\alpha}(1,0,0,\dots)\,s_{\lambda_\alpha}(u^{(\alpha)}),
    \]
    where the sum runs over all $m$-tuples of partitions with
    $|\lambda_0|+\dots+|\lambda_{m-1}|=n$, and $s_\lambda(1,0,0,\dots)$ denotes the Schur
    function evaluated at $p_1=1$, $p_k=0$ for $k\ge2$, which equals $\dim\lambda/|\lambda|!$.
\end{proposition}
\begin{proof}
    In the variables $u^{(\alpha)}$ one has $q^{(0)}_1=\sum_\alpha u^{(\alpha)}_1$, so by the
    Cauchy identity
    $e^{q^{(0)}_1}=\prod_\alpha e^{u^{(\alpha)}_1}
    =\prod_\alpha\sum_{\lambda}s_\lambda(1,0,0,\dots)\,s_\lambda(u^{(\alpha)})$.
    By Proposition~\ref{Pp:ChangeVar} and Corollary~\ref{Cor:CJTransfer}, the operators
    $\mathfrak{CJ}_0=\mathcal{CJ}_0=m\sum_\alpha\mathcal{CJ}_{u^{(\alpha)}}$ and
    $\mathfrak{CJ}_j=\mathcal{CJ}_{pj}=\sum_\alpha\zeta^{pj\alpha}E_{u^{(\alpha)}}$ act on
    $\prod_\alpha s_{\lambda_\alpha}(u^{(\alpha)})$ by the scalars $c_0(\overline\lambda)$ and
    $c_{pj}(\overline\lambda)$, since $\mathcal{CJ}\,s_\lambda=\bigl(\sum_{\square\in\lambda}c(\square)\bigr)s_\lambda$
    and $E\,s_\lambda=|\lambda|\,s_\lambda$. Taking the component of degree $n$ in
    Corollary~\ref{Cor:exp(p1)Gm} gives the claim.
\end{proof}
\begin{remark}\label{Rem:V0only}
    Only the eigenspace $V_0$ contributes to the Hurwitz numbers. Indeed, the identity class
    does not split, so the identity element $e_n$ of $G(m,p,n)$ lies in $V_0$, and $V_0$ is
    preserved by the operators $T_j$ (assertion~\ref{Item:Commut} of
    Theorem~\ref{Th:CJTh1}); hence $T_0^{n_0}T_1^{n_1}\cdots T_{w-1}^{n_{w-1}}e_n\in V_0$ for
    all $n_0,\dots,n_{w-1}$. This is consistent with Remark~\ref{Rk:EqualSplit}: the Hurwitz
    numbers do not distinguish split classes. The eigenspaces $V_k$ with $k\neq0$, and with
    them the smaller wreath products and the constants of
    Proposition~\ref{Prop:ProjCJExplicit}, would be needed only for a refinement of the
    Hurwitz numbers that distinguishes split classes.
\end{remark}
	\subsection{Consequences of the cut-and-join equation}
    \subsubsection{Factorization and the KP hierarchy}\label{Sec:KP}

	The KP hierarchy is one of the best-known and most studied integrable
	hierarchies; see e.g.~\cite{Kra21,Kaz09,DJM00} for details.
	We recall the following proposition.
    	\begin{proposition}\label{Pp:Sato}
		There exists a Lie algebra $\mathcal G$ of differential operators on
		the space $\Complex[[q_1,q_2,\dots]]$ having the following properties:
		\begin{enumerate}
			\item\label{It:GLInf} $\mathcal G$ is isomorphic to a
			one-dimensional central extension $\widehat{\mathfrak{gl}(\infty)}$ of
			a Lie algebra $\mathfrak{gl}(\infty)$ of infinite matrices
			$(x_{ij})_{i,j \in \Integer}$ having nonzero elements at a finite
			set of diagonals.

			\item\label{It:F2F3} The Euler field $E$ and the classical cut-and-join
			operator $\mathcal{CJ}$ belong to $\mathcal G$.

			\item\label{It:Orbit} For any $\tau$-function $f$ and any $X \in
			\mathcal G$, the power series $e^X f$ is a $\tau$-function,
			too.
		\end{enumerate}
	\end{proposition}
	Denote by
	\[
		H(\beta;q_1,q_2,\dots)\bydef e^{\beta\,\mathcal{CJ}}\,e^{q_1}
	\]
	the generating function of the classical (not necessarily connected) simple Hurwitz
	numbers, where $\mathcal{CJ}$ is the classical cut-and-join operator~\eqref{Eq:CJA}.
	It is a $\tau$-function of the KP hierarchy for every value of $\beta$, by
	Proposition~\ref{Pp:Sato}, since $e^{q_1}$ is a $\tau$-function. In \cite{FGK24} it was
	shown that, after the change of variables of Proposition~\ref{Pp:ChangeVar}, the
	generating function $\mathcal H^{G(m,1)}$ is an $m$-parameter family of $\tau$-functions,
	independently in each set of variables $u^{(\alpha)}=(u^{(\alpha)}_1,u^{(\alpha)}_2,\dots)$.
	The same mechanism gives the following explicit factorization for $G(m,p,n)$.

	\begin{theorem}\label{Th:Factorization}
		Let $w=m/p$, let the variables $u^{(\alpha)}_i$ be as in
		Proposition~\ref{Pp:ChangeVar}, and put
		$\gamma_\alpha\bydef\sum_{j=1}^{w-1}\beta_j\,\zeta^{pj\alpha}$ for $\alpha=0,\dots,m-1$,
		where $\zeta=e^{2\pi i/m}$. Then the generating function $\mathcal{H}^{G(m,p)}$
		of~\eqref{Eq:GenFunctTotal}, written in the variables $u^{(\alpha)}_i$, is
		\[
			\mathcal H^{G(m,p)}(\beta_0,\dots,\beta_{w-1},\mathbf q)
			=\prod_{\alpha=0}^{m-1}
			H\bigl(m\beta_0;\,e^{\gamma_\alpha}u^{(\alpha)}_1,\,e^{2\gamma_\alpha}u^{(\alpha)}_2,\,e^{3\gamma_\alpha}u^{(\alpha)}_3,\dots\bigr).
		\]
		In particular, since $\gamma_{\alpha+w}=\gamma_\alpha$, the $m$ factors are $p$ copies,
		in different sets of variables, of $w$ functions. For $p=m$ all the factors coincide,
		and $\mathcal H^{G(m,m)}(\beta_0,\mathbf q)=\prod_{\alpha=0}^{m-1}H(m\beta_0;u^{(\alpha)})$.
	\end{theorem}
	\begin{proof}
		By Corollary~\ref{Cor:exp(p1)Gm},
		$\mathcal H^{G(m,p)}=\exp\bigl(\beta_0\mathcal{CJ}_0+\sum_{j=1}^{w-1}\beta_j\mathcal{CJ}_{pj}\bigr)e^{q^{(0)}_1}$.
		By Proposition~\ref{Pp:ChangeVar}, in the variables $u^{(\alpha)}$,
		\[
			\beta_0\,\mathcal{CJ}_0+\sum_{j=1}^{w-1}\beta_j\,\mathcal{CJ}_{pj}
			=\sum_{\alpha=0}^{m-1}\Bigl(m\beta_0\,\mathcal{CJ}_{u^{(\alpha)}}+\gamma_\alpha\,E_{u^{(\alpha)}}\Bigr),
		\]
		and $q^{(0)}_1=\sum_\alpha u^{(\alpha)}_1$, so that $e^{q^{(0)}_1}=\prod_\alpha e^{u^{(\alpha)}_1}$.
		The operators attached to different values of $\alpha$ act on different sets of
		variables and commute, and $\mathcal{CJ}_{u^{(\alpha)}}$ commutes with $E_{u^{(\alpha)}}$
		since it preserves the degree. Hence
		\[
			\mathcal H^{G(m,p)}
			=\prod_{\alpha=0}^{m-1}e^{\gamma_\alpha E_{u^{(\alpha)}}}\,e^{m\beta_0\,\mathcal{CJ}_{u^{(\alpha)}}}\,e^{u^{(\alpha)}_1}
			=\prod_{\alpha=0}^{m-1}e^{\gamma_\alpha E_{u^{(\alpha)}}}\,H(m\beta_0;u^{(\alpha)}),
		\]
		and the claim follows since $e^{\gamma E}$ acts on power series by
		$f(q_1,q_2,\dots)\mapsto f(e^{\gamma}q_1,e^{2\gamma}q_2,\dots)$. Finally,
		$\gamma_{\alpha+w}=\gamma_\alpha$ because $\zeta^{pw}=\zeta^m=1$.
	\end{proof}

	The KP property of the generating function is now inherited from that of $H$.

	\begin{corollary}\label{Th:HGpsolKP}
		For all values of $\beta_0,\dots,\beta_{w-1}$, the generating function
		$\mathcal{H}^{G(m,p)}$, written in the variables $u^{(\alpha)}_i$, is a $\tau$-function of
		the KP hierarchy in each set of variables $u^{(\alpha)}=(u^{(\alpha)}_1,u^{(\alpha)}_2,\dots)$,
		the other variables being fixed.
	\end{corollary}
	\begin{proof}
		By Theorem~\ref{Th:Factorization}, as a function of $u^{(\alpha)}$ the generating
		function $\mathcal H^{G(m,p)}$ is a non-zero constant multiple of
		$e^{\gamma_\alpha E}\,e^{m\beta_0\,\mathcal{CJ}}\,e^{u^{(\alpha)}_1}$. Since $e^{u_1}$ is a
		$\tau$-function and $\mathcal{CJ}$ and $E$ belong to $\mathcal G$, the claim follows from
		item~\ref{It:Orbit} of Proposition~\ref{Pp:Sato}.
	\end{proof}

	For $p=1$, Theorem~\ref{Th:Factorization} and Corollary~\ref{Th:HGpsolKP} recover the
	results of~\cite{FGK24}. In all cases the KP property comes from that of the classical
	generating function $H$, transported by the change of variables of
	Proposition~\ref{Pp:ChangeVar}; the only feature specific to $G(m,p,n)$ is the
	periodicity $\gamma_{\alpha+w}=\gamma_\alpha$ of the rescalings.

\subsubsection{Ramified coverings and an ELSV formula}\label{Subsec:Coverings}

Since most of the results in this section follow directly from
\cite{FGK24} and \cite{ZZ12}, we keep the exposition brief and refer
the reader to those works for details and proofs.

As the Hurwitz numbers for $G(m,p,n)$ considered here are obtained
by restricting the Hurwitz numbers for $G(m,1,n)$, see
Definition~\ref{Def:HurwNumb}, their interpretation in terms of
ramified coverings is obtained by a corresponding restriction of the
notion of a $G(m,1,n)$-ramified cover introduced in \cite{FGK24},\cite{ZZ12}.
More precisely, we consider $G(m,1,n)$-ramified covers whose monodromy
takes values in the subgroup
\[
G(m,p,n)\subset G(m,1,n).
\]
Throughout, conjugacy is taken in the ambient group $G(m,1,n)$; in
particular, we do not distinguish conjugacy classes that split upon
restriction to $G(m,p,n)$.
    
    \noindent A $G(m,1,n)-$ramified cover $(\pi,f)$ of degree $mn$ over $\Complex P^1$
			is an ordinary ramified cover  $f$ of degree $n$: 
			\begin{align}
				f : M \to \Complex P^1
			\end{align} 
			with a set of critical values $Y$ together with a 
			smooth curve $\tilde{M}$ with a left $\Integer/m\Integer-$action and 
			$\Integer/m\Integer$-equivariant map ($\Integer /m \mathbb Z$ acts trivially on $M$)
			$
				\pi: \tilde{M}\to M
			$
			such that 
			\begin{equation}
				\pi' : \tilde{M} - \pi^{-1}(f^{-1}(Y))\to M - f^{-1}(Y),
			\end{equation}
			 where $\pi'$ is the restriction of $\pi$
			to $\tilde{M} - \pi^{-1}(f^{-1}(Y))$, is a principal  $\mathbb Z/m\mathbb Z$- bundle map.

			Two $G(m,1,n)-$ramified covers
			\begin{equation}
				F: \tilde{M} \xrightarrow{{\pi}} M
				\xrightarrow{{f}}\Complex P^1
			\end{equation}
			and 
			\begin{equation}
				F': \tilde{M'} \xrightarrow{{\pi'}} M'
				\xrightarrow{{f'}} \Complex P^1
			\end{equation}
			
			\noindent are said to be equivalent if there is a pair of biholomorphic maps
			$\tilde{\phi}: \tilde{M}\to\tilde{M}' $ and $\phi: M\to M'$
   such that $\tilde{\phi}$ is $\Integer/m\Integer$-equivariant and the
			following diagram commutes
			\begin{center}
				\begin{tikzcd}
					\tilde{M} \arrow[d, "\tilde{\phi}"] \arrow[r,"\pi"]     & M \arrow[r,"f"] \arrow[d, "\phi"]    & \Complex P^1 \arrow[d, "id"]\\
					\tilde{M}' \arrow[r,"\pi'"]                         & M' \arrow[r,"f'"]                       & \Complex P^1.
				\end{tikzcd}
			\end{center}
			
			An automorphism of a $G(m,1,n)-$ramified cover $(f,\pi)$ is a pair of biholomorphic maps
			$\tilde{\phi}: \tilde{M}\to\tilde{M} $ and $\phi: M\to M$ such that $\tilde{\phi}$
			is $\Integer/m\Integer$-equivariant and the 
			following diagram commutes
			\begin{center}
				\begin{tikzcd}
					\tilde{M} \arrow[d, "\tilde{\phi}"] \arrow[r,"\pi"]     & M \arrow[r,"f"] \arrow[d, "\phi"]    & \Complex P^1 \arrow[d, "id"]\\
					\tilde{M} \arrow[r,"\pi"]                         & M \arrow[r,"f"]                       & \Complex P^1.
				\end{tikzcd}
			\end{center}

        The monodromy of $G(m,1,n)$-ramified covers was described in detail in
\cite{ZZ12}; we recall here only the facts that will be needed below, and pin down the condition
for a $G(m,1,n)-$cover to be a $G(m,p,n)$ cover.

Let
\[
\widetilde{M} \xrightarrow{\pi} M \xrightarrow{f} \mathbb{CP}^{1}
\]
be a $G(m,1,n)$-ramified cover, and let $Y\subset \mathbb{CP}^{1}$ denote
its set of critical values. The monodromy of $f$, together with the
monodromy of $\pi$ along the lifts of loops in
$\mathbb{CP}^{1}\setminus Y$, determines a homomorphism
\[
\mathfrak{M}\colon
\pi_1(\mathbb{CP}^{1}\setminus Y)
\longrightarrow
G(m,1,n).
\]
A $G(m,p,n)$-ramified cover is a $G(m,1,n)$-ramified cover for which
\[
\operatorname{Im}(\mathfrak{M})\subseteq G(m,p,n)\subset G(m,1,n).
\]
Equivalently, its monodromy representation factors as
\[
\mathfrak{M}\colon
\pi_1(\mathbb{CP}^{1}\setminus Y)
\longrightarrow G(m,p,n)
\hookrightarrow
G(m,1,n)\simeq(\mathbb{Z}/m\mathbb{Z})\wr S_n.
\]

The representation $\mathfrak{M}$ is well defined up to conjugation in
$G(m,1,n)$ (recall once more that the Hurwitz numbers ignore the splitting
of the classes). Conversely, a homomorphism
\[
\pi_1(\mathbb{CP}^{1}\setminus Y)
\longrightarrow G(m,p,n)
\]
determines a $G(m,p,n)$-ramified cover up to equivalence. Thus,
equivalence classes of such covers are described by conjugacy classes
of their monodromy representations; see \cite{ZZ12} for the
construction and proofs.

Consequently, the ramification type over a branch point is encoded by
the $G(m,1,n)$-conjugacy class of its monodromy, where the monodromy
itself is required to lie in $G(m,p,n)$.
This allows us to formulate the ramification conditions entering the
definition of the corresponding Hurwitz numbers directly in terms of
conjugacy classes as follows:

		We say that a $G(m,p,n)$-ramified cover $(\pi,f)$ of degree $mn$
		over $\Complex P^1$ has profile $(\overline{\lambda},\mathbf n)$, where
		$\mathbf n=(n_0,n_1,\dots,n_{w-1})$, if:

			\begin{itemize}

				\item besides $\infty$, there are $n_0+\dots+n_{w-1}$ critical values
				$y_{j,i}$, $0\le j\le w-1$, $1\le i\le n_j$, in $\Complex P^1$; the monodromy
				over each $y_{0,i}$ lies in $\mathcal R$, and for $j\ge1$ the monodromy over each
				$y_{j,i}$ lies in $\mathcal L^{pj}$;

				\item the monodromy over $\infty$ lies in $C_{\overline{\lambda}}$;

				\item the map $f\circ \pi$ is unramified outside of $Y= \{\infty\} \cup
				\{y_{j,i}\}$.
			\end{itemize}
            Then $h^{G(m,p,n)}_{\mathbf n,\overline{\lambda}}$
		is the number of isomorphism classes of $G(m,p,n)$-ramified covers $(\pi,f)$ of degree $mn$
		over $\Complex P^1$ having profile $(\overline{\lambda},\mathbf n)$, each counted with
		the weight $1/|\mathrm{Aut}(\pi,f)|$.

    We conclude this section by giving an ELSV-type formula~\cite{ELSV01} for the $G(m,p,n)$
    Hurwitz numbers.
    Recall the change of variables~\eqref{Eq:ChangeVarRecall},
    $q_i^{(k)}=\sum_{\alpha=0}^{m-1}\zeta^{k\alpha}u_i^{(\alpha)}$ with
    \(\zeta=e^{2\pi i/m}\), which equivalently gives
    \(u_i^{(\alpha)}=\frac{1}{m}\sum_{a=0}^{m-1}\zeta^{-a\alpha}q_i^{(a)}.\)
Define \(\gamma_\alpha=\sum_{r=1}^{w-1}\beta_r\zeta^{pr\alpha}.\)
For a partition \(\mu=(\mu_1,\ldots,\mu_\ell)\), introduce the quantities
\(|\mu|=\sum_{i=1}^{\ell}\mu_i\) and \(b(g,\mu)=2g-2+\ell+|\mu|\).
As in~\cite[Theorem~6.3]{FGK24}, Theorem~\ref{Th:Factorization} gives the following.
\begin{theorem}
    \label{Th:ELSV}The logarithm of the total generating function $\mathcal H^{G(m,p)}$
    of~\eqref{Eq:GenFunctTotal}, written in the variables $u^{(\alpha)}$, equals 
\[\label{Eq:ELSV}
\begin{aligned}
\log\mathcal H^{G(m,p)}
={}&
\sum_{\alpha=0}^{m-1}
\sum_{\substack{
g\ge 0,\;\ell\ge 1\\
\mu_1,\ldots,\mu_\ell\ge 1
}}
\frac{(m\beta_0)^{b(g,\mu)}}{\ell!}
e^{|\mu|\gamma_\alpha}
\times
\left(
\prod_{i=1}^{\ell}
\frac{\mu_i^{\mu_i}}{\mu_i!}
\right)
\left(
\int_{\overline{\mathcal M}_{g,\ell}}
\frac{\Lambda_{g,\ell}}
{\displaystyle\prod_{i=1}^{\ell}(1-\mu_i\psi_i)}
\right)
\prod_{i=1}^{\ell}
u_{\mu_i}^{(\alpha)} .
\end{aligned}
\]
  where $\overline{\mathcal M}_{g,\ell}$ is the Deligne--Mumford compactification of the moduli space of
  genus $g$ curves with $\ell$ marked points, $\Lambda_{g,\ell}$ is the total Chern class of the dual of 
  the Hodge vector bundle, and $\psi_i$ are the corresponding $\psi$-classes.
  
\end{theorem}
\begin{proof}
    By Theorem~\ref{Th:Factorization},
    $\log\mathcal H^{G(m,p)}=\sum_{\alpha=0}^{m-1}\log H\bigl(m\beta_0;\,e^{\gamma_\alpha}u^{(\alpha)}_1,\,e^{2\gamma_\alpha}u^{(\alpha)}_2,\dots\bigr)$.
    The ELSV formula~\cite{ELSV01} for the classical generating function reads
    \[
    \log H(\beta;q_1,q_2,\dots)=\sum_{\substack{g\ge 0,\;\ell\ge 1\\ \mu_1,\ldots,\mu_\ell\ge 1}}
    \frac{\beta^{b(g,\mu)}}{\ell!}
    \left(\prod_{i=1}^{\ell}\frac{\mu_i^{\mu_i}}{\mu_i!}\right)
    \left(\int_{\overline{\mathcal M}_{g,\ell}}\frac{\Lambda_{g,\ell}}{\prod_{i=1}^{\ell}(1-\mu_i\psi_i)}\right)
    \prod_{i=1}^{\ell}q_{\mu_i},
    \]
    and substituting $\beta=m\beta_0$ and $q_{\mu_i}=e^{\mu_i\gamma_\alpha}u^{(\alpha)}_{\mu_i}$
    gives~\eqref{Eq:ELSV}, since $\prod_{i}e^{\mu_i\gamma_\alpha}=e^{|\mu|\gamma_\alpha}$.
\end{proof}

\begin{remark}
    The restriction to coloured partitions satisfying~\eqref{Eq:G(mpn)} can be seen directly
    in~\eqref{Eq:ELSV}.
    After substituting the change of variables \(u_i^{(\alpha)}=\frac{1}{m}\sum_{a=0}^{m-1}\zeta^{-a\alpha}q_i^{(a)}\)
    into~\eqref{Eq:ELSV} and summing over $\alpha$, the coefficient of a
    monomial \(q_{\mu_1}^{(a_1)}\cdots q_{\mu_\ell}^{(a_\ell)}\)  
    contains \(\frac1{m^\ell}\sum_{\alpha=0}^{m-1}\zeta^{-\alpha S}e^{|\mu|\gamma_\alpha},\)
    where \(S = a_1+\dots+a_\ell\). Rewrite the sum as
    \[
\begin{aligned}
\sum_{\alpha=0}^{m-1}\zeta^{-\alpha S}e^{|\mu|\gamma_\alpha}
&=
\sum_{r=0}^{w-1}\Bigl(
\zeta^{-rS}e^{|\mu|\gamma_r}+\zeta^{-(r+w)S}e^{|\mu|\gamma_{r+w}}+\cdots
+\zeta^{-(r+(p-1)w)S}
e^{|\mu|\gamma_{r+(p-1)w}}
\Bigr).
\end{aligned}
\]
Since $\gamma_{\alpha+w} = \gamma_\alpha$, we get
\[\sum_{\alpha=0}^{m-1}
\zeta^{-\alpha S}e^{|\mu|\gamma_\alpha}
=
\sum_{\alpha=0}^{w-1}
\zeta^{-\alpha S}e^{|\mu|\gamma_\alpha}
\left(
1+\zeta^{-wS}+\cdots+\zeta^{-(p-1)wS}
\right).\]

    Since $\zeta^{w}=e^{2\pi i/p}$, the factor in parentheses is non-zero if and only if
    $S \equiv 0 \pmod p$, so only monomials whose total colour is divisible by $p$ occur.
\end{remark}

	\section{The groups \texorpdfstring{$G(m,m,n)$}{G(m,m,n)} and ribbon decompositions}\label{Sec:Ribbon}
	We extend the oriented ribbon construction for the hyperoctahedral group from
    \cite{Fes23} to \(G(m,m,n)\) by gluing ribbons in orbits of a free cyclic action of order \(m\).
	Recall notations and definitions from
	\cite{BF24} needed for the section, see the reference for details. A {\em
		decorated-boundary surface}, denoted DBS from now on, with $n$ marked points is a
	surface with the boundary $\partial M$ and the marked points $a_1 \dots, a_n
	\in \partial M$ satisfying some nontriviality conditions. All DBS in this section are
	assumed oriented.
	
	If $M$ is an oriented DBS with $n$ marked points then one defines its
	{\em boundary permutation} $\Sigma(M) \in S_n$ as follows:
	$\Sigma(M)(i) = j$ if the marked points $a_i$ and $a_j$ belong to the
	same connected component of the boundary $\partial M$ and $a_j$ immediately
	follows $a_i$ as one moves around the boundary in the positive
	direction (according to the orientation).
	
	A {\em ribbon} is a long narrow rectangle $\rho$ with alternating
	black and white vertices; black vertices are joined by a diagonal. For
	a DBS $M$ and $1 \le i < j \le n$, denote by $G[i,j] M$ the result of
	gluing of a ribbon to $M$ (more precisely a surgery) such that the black vertices are identified
	with the marked points $a_i$ and $a_j$ and the short sides are glued
	to short segments of $\partial M$ containing $a_i$ and $a_j$ and directed
	according to the orientation of $\partial M$. Apparently, $G[i,j] M$ is an
	oriented DBS with the same marked points; we call $G[i,j]$ an
	operation of {\em ribbon gluing}.
	
	A {\em ribbon decomposition} of the DBS $M$ and denoted from
	now on $RD(M)$ is an
	orientation-preserving diffeomorphism of $M$ with the DBS $G[i_m,j_m]
	\dots G[i_1,j_1] E_n$ obtained by consecutive ribbon gluing to a union
	$E_n$ of $n$ disks each one having one marked point $a_i$ on its
	boundary. The image in $M$ of the $k$-th ribbon glued is also called a
	ribbon (number $k$) and is denoted $\rho_k \subset M$.

	We fix a DBS $M$ with $mn$ marked points
	$a_1,\dots, a_{mn}$ on its boundary. Let an orientation-preserving diffeomorphism
    \[
    \mathcal{T}: M\mapsto M
    \]
	satisfying
    \[\label{Eq:Torderm}
    T^m=id_M \text{ and } T^r \text{ has no fixed point for } 1\leq r< m.
    \]
    In particular the action of $T$ on the set of marked points is free.
	We now describe the possible distribution of marked points on the boundary (compare
	with the description of $\beta_\alpha$-cycle after proposition \ref{Prop:Embedding}).
	
	\begin{enumerate}
		\item There exists $m$ connected boundary components
		$D_1,\dots,D_{m}\in\partial M$, and the the diffeomorphism
		$\mathcal{T}$ exchanges them as follows:
		$\mathcal{T}(D_1) = D_2,\ \mathcal{T}^2(D_1)=\mathcal{T}(D_2) = D_3,\dots,
		\mathcal{T}^{m-1}(D_1)=\mathcal{T}(D_{m-1}) = D_{m}$ and \(\mathcal T(D_m)=D_1.\) In particular every connected component $D_i$
		have the same number of marked point $\lambda_s^{(0)}$.
		
		\item Fix an integer $\alpha$ in $\{1,\dots,m-1\}$ and denote by $k$ the first integer such that 
	$k\alpha\mod m = 0$. Denote also by $g:= \gcd(m,\alpha)-1$.
		Then there exists $g+1$ connected boundary components
		$D_0,\dots,D_{g}\in\partial M$, and the diffeomorphism
		$\mathcal{T}$ such that:
		\(\mathcal T(D_r)=D_{r+1}\quad(0\le r<g),
\text{ and }
\mathcal T(D_g)=D_0.\) In addition, the cyclic order of the marked points induced by the orientation of the boundary is
that of a \(\beta_\alpha\)-cycle of length \(\lambda_s^{(\alpha)}\).
		In particular every connected component $D_i$ have the same number 
		of marked point $k\lambda^{(\alpha)}_s$.
	\end{enumerate}

    For each \(\alpha=0,\ldots,m-1\), denote by $\ell^{(\alpha)}$ the length of the partition
	$\lambda^{(\alpha)}$.
	Then the \(\lambda^{(\alpha)}\)
form a coloured partition
	$\overline{\lambda}=[\lambda^{(0)},\dots ,\lambda^{(m-1)}]$ of $n$. 
	    Finally we restrict ourselves to coloured partitions satisfying
	$\sum\limits_{1\leq\alpha\leq m-1} \alpha\ell^{(\alpha)}\equiv 0 \mod m$
	(compare with the definition of $G(m,m,n)$ in~\eqref{Eq:G(mpn)}).

	Let $RD(M)$ a ribbon decomposition 
	of a $DBS\ M$. We suppose that the ribbons of $RD(M)$ are $\mathcal{T}$-invariant, 
	so that the ribbons come in $m$-tuples.
	Let $q$ $m-$tuples of ribbons
	$(\rho_1,\dots,\rho_m,\rho_{m+1},\dots,\rho_{2m},\dots,\rho_{qm})$,
	and define the permutation $\sigma = (1,\dots,m)(m+1,\dots,2m)\dots((q-1)m+1,\ldots,qm)$,
	then by $\mathcal{T}$ invariance $\mathcal{T}(\rho_t)=\rho_{\sigma(t)}$.
	Now if the diagonal of $\rho_t$ joins the points $a_i$ with $a_j$,
	then the diagonal of the ribbon $\mathcal{T}(\rho_t)=\rho_{\sigma(t)}$ joins the
	two points $\mathcal{T}(a_i)$ and $\mathcal{T}(a_j)$.

	We now have all the ingredients for the main definition.
	
	\begin{definition}
		Define the permutation $\sigma = (1,\dots,m)(m+1,\dots,2m)\dots((q-1)m+1,\ldots,qm)$,
		and let the coloured partition $\overline{\lambda}$ satisfying
		$\sum\limits_{1\leq\alpha\leq m-1} \alpha\ell^{(\alpha)}\equiv 0 \mod m$.
		
		A {\em $G_m$-ribbon decomposition} with the profile
		$(\overline{\lambda},q)$ is a DBS $M$ with $mn$ marked points equipped
		with an order $m$ smooth orientation-preserving diffeomorphism $\mathcal T: M \to M$ satisfying
        the condition~\eqref{Eq:Torderm} and a
		$\mathcal T$-invariant ribbon decomposition $RD(M)$ such that
		\begin{enumerate}
			\item $\mathcal T$ sends the marked point to marked point such that \(\mathcal T(a_i)=a_{\tau(i)}.\)
			
			\item The distribution of marked points on the boundary is described by the coloured partition
			$\overline{\lambda}$.

			\item There are $q$ $m-$tuples of ribbons (i.e $qm$ ribbons in total),
			in the $RD(M)$ and they are $\mathcal T$-invariant.
			
			\item $\mathcal T$ sends the ribbon $\rho_k$ to $\rho_{\sigma(k)}$ for
			$k=1,\dots,qm$.
		\end{enumerate}
	\end{definition}

The space obtained from a $G_m$-ribbon decomposition is a $DBS$ with a ribbon decomposition
given by \[
R_1^{\alpha_1}R_2^{\alpha_2}\dots R^{\alpha_q}_qE_{mn}
\]
where each $R^{\alpha_s}_s$ is a gluing operation 
\[\label{Eq:GlueRib}
R_s^{\alpha_s}
=
\prod_{r=0}^{m-1}
G\bigl[\tau^r(i_s),\tau^{r+\alpha_s}(j_s)\bigr],
\]
for an $\alpha_s\in\{0,\dots,m-1\}$, $i_s< j_s$ and $i_s,j_s\in\{1,\dots ,n\}$,
where the order of the gluing is exactly as in~\eqref{Eq:GlueRib} (compare with~\eqref{Eq:rij}).

$G_m$-ribbon decompositions can be sorted into equivalence classes: 
We say that $(M_1,T_1,R_1)$ and $(M_2,T_2,R_2)$, where $M_i$ is the manifold with boundary,
$T_i$ the smooth orientation preserving diffeomorphism and $R_i$ the ribbon decomposition,
are equivalent if there exists an orientation-preserving diffeomorphism $f: M_1\to M_2$ mapping
marked points of $M_1$ to the marked point of $M_2$ with the same numbers, each ribbon of $R_1$ 
to the ribbon of $R_2$ with the same number and commuting with the symmetries: $f\circ T_1=T_2\circ f$.
Remark that because $T$ has no fixed point, and $T$ preserves the marked points there is a natural projection $p$ of a $G_m$-ribbon decomposition
$M$ with $mn$ marked points to a $DBS$ $\overline{M}$ with $n$ marked points. The projection satisfies $p(a_i)=p(\tau^{\alpha}(a_i))=b_i$
for $i=1,\dots,n$ and $\alpha=1,\dots,m-1$, where $p$ is the natural projection. Furthermore each
$m-$tuple of ribbons say $\rho_1,\dots,\rho_m$ is sent to one ribbon $\rho$.

\begin{theorem}
    \label{Th:Ribbon}Let $\overline{\lambda}$ be a coloured partition of $n$ and $m$ a positive integer.
    There is a one to one correspondence between sequences of reflections in the group $G(m,m,n)$
    having profile $(\overline\lambda,q)$ and equivalence classes of $G_m$-ribbon decompositions having
    the same profile.
\end{theorem}

\begin{proof}
    The bijection is given by relating sequences of reflections (see~\eqref{Eq:rij}) 
    	\begin{equation}
		r^{(\alpha_1)}_{i_1j_1}\dots r^{(\alpha_q)}_{i_qj_q}
	\end{equation}  
    with gluing 
    \[
R_1^{\alpha_1}R_2^{\alpha_2}\dots R^{\alpha_q}_q.
\]
By~\cite[Theorem~1.11]{BF24} the boundary permutation of $M$ is equal to $r^{(\alpha_1)}_{i_1j_1}\dots r^{(\alpha_q)}_{i_qj_q}\in G(m,m,n)$,
and the product belongs to $C_{\overline{\lambda}}$.
\end{proof}
\section*{Declaration of AI use}

AI was used solely to improve the language, clarity, and
presentation of the manuscript. All mathematical content is the 
responsibility of the authors.

\end{document}